\documentclass[preprint,12pt]{elsarticle}

\usepackage{amsmath,amssymb,amsthm,mathtools}
\usepackage{enumitem,xspace}
\usepackage{microtype}
\usepackage[hidelinks]{hyperref}
\hypersetup{pdftitle={Noncoercive L1 theory for  the compression-activated nonlinear
$\alpha$-regularization of scalar conservation laws},
 pdfkeywords={scalar conservation laws, m-T-accretive operators, $L^1$-contraction
semigroups, bounded variation, pseudo-viscosity, vanishing regularization},
 pdfauthor={Yuncherl Choi, Bong-Sik Kim, DooSeok Lee}}
 \usepackage{xcolor}

\newcommand{\doi}[1]{doi:\,\href{https://doi.org/#1}{\nolinkurl{#1}}}
\biboptions{sort&compress}
\theoremstyle{plain}
\newtheorem{theorem}{Theorem}[section]
\newtheorem{proposition}[theorem]{Proposition}
\newtheorem{lemma}[theorem]{Lemma}
\newtheorem{corollary}[theorem]{Corollary}
\theoremstyle{definition}
\newtheorem{definition}[theorem]{Definition}
\newtheorem{assumption}[theorem]{Assumption}
\newtheorem{example}[theorem]{Example}
\theoremstyle{remark}
\newtheorem{remark}[theorem]{Remark}
\newcommand{\R}{\mathbb{R}}
\newcommand{\TV}{\operatorname{TV}}
\newcommand{\sgn}{\operatorname{sgn}}
\newcommand{\Kruzkov}{Kruzhkov\xspace}

\numberwithin{equation}{section}

\begin{document}
\makeatletter
\ifdefined\check@mathfonts\check@mathfonts\fi
\makeatother
\begin{frontmatter}
\title{
Noncoercive \texorpdfstring{$L^1$}{L1} Theory for  the Compression-Activated Nonlinear
$\alpha$-Regularization of Scalar Conservation Laws
}
\author[inst1]{Yuncherl Choi}
\ead{yuncherl@kw.ac.kr}
\author[inst2]{Bong-Sik Kim}
\ead{bkim2026@hongik.ac.kr}
\author[inst3]{DooSeok Lee\corref{cor1}}
\ead{dslee@dgist.ac.kr}
\cortext[cor1]{Corresponding author.}
\affiliation[inst1]{organization={Ingenium College,
Kwangwoon University}, addressline={20 Kwangwoon-ro, Nowon-gu},
city={Seoul}, postcode={01897}, country={Republic of Korea}}
\affiliation[inst2]{organization={Department of General Studies,
Hongik University}, addressline={2639 Sejong-ro, Jochiwon-eup},
city={Sejong}, postcode={30016}, country={Republic of Korea}}
\affiliation[inst3]{organization={Department of Liberal Arts and Sciences,
Daegu Gyeongbuk Institute of Science and Technology (DGIST)},
addressline={333 Techno Jungang Daero, Hyeonpung-eup, Dalseong-gun},
city={Daegu}, postcode={42988}, country={Republic of Korea}}

\begin{abstract}
We establish a well-posedness and convergence theory for
the compression-activated nonlinear
$\alpha$-regularization (CAN-$\alpha$) of scalar
conservation laws. The model features a one-sided,
noncoercive nonlinear diffusion that acts only on
negative spatial slopes and vanishes on nonnegative
slopes. For general $C^2$ fluxes and bounded BV
initial data in an affine $L^1$ space, we prove
global existence, uniqueness, and continuous
dependence on initial data through an
order-preserving $L^1$-contraction semigroup
generated by an $m$-$T$-accretive operator.
 The construction is independent of the
parabolic regularization path.

As the regularization parameter $\alpha\to0^+$,
we establish quantitative convergence of the
CAN-$\alpha$ solutions to the Kruzhkov entropy
solution of the underlying scalar conservation law,
with an $O(\sqrt{\alpha})$ error in $L^1$,
uniformly on bounded time intervals.
\end{abstract}

\begin{keyword}
scalar conservation laws \sep m-T-accretive operators \sep $L^1$-contraction
semigroups \sep bounded variation \sep pseudo-viscosity
\sep vanishing regularization
\MSC[2020] 35L65 \sep 35K65 \sep 47H06 \sep 47H20
\end{keyword}
\end{frontmatter}

\section{Introduction}\label{sec:intro}

Motivated by \cite{LeeChoiKimPINN}, we introduce
a regularization parameter $\alpha>0$ and, with
$p_-:=\max\{-p,0\}$, define
\begin{equation}\label{eq:Gamma}
 \Gamma(p):=\tfrac12(p_-)^2,\qquad A_\alpha(p):=-\alpha^2\Gamma(p),
 \qquad p\in\R.
\end{equation}
We investigate the initial-value problem for
\begin{equation}\label{eq:model}
 v_t+\partial_x f(v)=\partial_xA_\alpha(v_x),
 \qquad x\in\R,\quad t>0.
\end{equation}
We call \eqref{eq:model} the \emph{compression-activated nonlinear
$\alpha$-regularization (CAN-$\alpha$) equation}.
Unlike the length-scale regularization in
\cite{LeeChoiKimPINN}, which originates from
Leray-type filtering, the present model employs
a one-sided nonlinear diffusion that acts only
on negative spatial slopes.
Here, $\alpha>0$
controls the strength of the nonlinear regularization,
which vanishes as $\alpha\to0^+$.

Since $A_\alpha'(p)=\alpha^2p_-\ge 0$, equation \eqref{eq:model} is
parabolic where $v_x<0$ and degenerates where $v_x\ge 0$.
Our objective is to establish the well-posedness of the CAN-\(\alpha\) equation
and to determine the limit of its solutions as $\alpha\to0^+$.

The corresponding limiting equation is the scalar conservation law
\begin{equation}\label{eq:cl}
 u_t+\partial_x f(u)=0,\qquad x\in\R,\ t>0.
\end{equation}
Solutions of \eqref{eq:cl} may develop shocks in finite time,
even from smooth initial data, and require an admissibility criterion
to restore uniqueness of weak solutions \cite{Kr,Bressan,Dafermos}.
A central aim is therefore to show that solutions of
\eqref{eq:model} select the \Kruzkov{} entropy solution of
\eqref{eq:cl} as the regularization vanishes.

The regularization in \eqref{eq:model} is closely related to a classical
shock-capturing technique,
namely the artificial viscosity of
von Neumann and Richtmyer \cite{vNR,RichtmyerMorton}. On a mesh of
width $h$, the choice $\alpha=c_qh$ with $c_q>0$ gives
\[
 \alpha^2\,\Gamma\!\left(\frac{v_{j+1}-v_j}{h}\right)
 =\frac{c_q^2}{2}\,(v_j-v_{j+1})_+^2,
\]
where $(s)_+:=\max\{s,0\}$, which is the quadratic viscosity in its
one-sided form, active only in compression.
The diffusion is monotone but noncoercive. The dissipation
$pA_\alpha(p)=\alpha^2(p_-)^3/2$ vanishes on $[0,\infty)$, so
provides no control on positive slopes.
 At the other extreme, both
$A_\alpha(p)$ and $A_\alpha'(p)$ are unbounded as $p\to-\infty$.
In particular, the boundedness required in flux pairings
\cite{Anzellotti,ChenFrid} must be proved. We write
$r_\alpha=-A_\alpha\ge0$ for the contribution of diffusion to the
total conservative flux $f(v)+r_\alpha(v_x)$.

\smallskip\noindent\textbf{Main results and proof strategy.}
The results below connect fixed-$\alpha$ well-posedness with
the vanishing-regularization limit.
For $f\in C^2(\R)$ we fix a smooth profile $\bar v$ with
constant, possibly different, tails.

\noindent\emph{(A) Well-posedness and $L^1$ stability.}
For each $\alpha>0$, an $m$-$T$-accretive operator generates an
order-preserving $L^1$-contraction semigroup $(S_t^\alpha)_{t\ge0}$
on each affine space $\bar v+L^1(\R)$, yielding global existence,
uniqueness of semigroup solutions, and continuous dependence on initial data.
The construction is independent of the uniformly parabolic regularization path. On bounded $BV$
states, we characterize the entropy condition by contact at jumps and on the Cantor part (Theorems~\ref{thm:stationary-range}
and~\ref{thm:m-accretive}, Proposition~\ref{prop:stationary-bv}
and Corollary~\ref{cor:contact}).

\noindent\emph{(B) Constitutive structure and regularity.}
For bounded BV initial data $v_0$ of the CAN-$\alpha$ equation, the truncated
negative slopes of uniformly parabolic approximations converge strongly
in $L^3$ on finite time strips.
Since no cancellation with the positive variation occurs, their limit
$q^\alpha$ satisfies $(D_xv^\alpha(t))^-=q^\alpha(t)\,dx$ for every $t>0$,
where $v^\alpha(t)=S_t^\alpha v_0$.
The approximate diffusion fluxes
converge strongly in $L^1\cap L^{3/2}$ to $-\alpha^2(q^\alpha)^2/2$
(Theorem~\ref{thm:general-constitutive-closure}).

\noindent\emph{(C) Additional solution properties.}
For solutions of the CAN-$\alpha$ equation, state-dependent barriers
bound $q^\alpha$ pointwise
(Theorem~\ref{thm:inverse-oleinik}). For data with values in $I=[m,M]$,
comparison with translates of the decreasing step from $M$ to $m$ gives
$\|q^\alpha(t)\|_\infty\le Q_I(t)$, where $Q_I(t)$ is the maximal slope
magnitude at time $t$ of the solution starting from that step
(Theorem~\ref{thm:extremal}). For uniformly convex $f$ we also prove $L^1$
contraction, and hence uniqueness, for $BV$ weak solutions with absolutely
continuous negative variation that satisfy the Oleinik bound
(Theorem~\ref{thm:intrinsicuniq}).

\noindent\emph{(D) Vanishing-$\alpha$ limit.}
For the same bounded $BV$ initial data, solutions $v^\alpha$
converge to the \Kruzkov{} entropy solution $u$ of \eqref{eq:cl},
with $L^1$ error $O(\alpha^{1/2})$ for general $C^2$ fluxes,
uniformly on bounded time intervals.
For concave fluxes, the estimate improves to
$O(\alpha^{2/3})$, with an optimal exponent
over this class. Under strict concavity,
we obtain the sharper bound
$O(\alpha\sqrt{1+|\log\alpha|})$
(Theorem~\ref{thm:limit}).
A decreasing step attains this rate for $f=0$ (Proposition~\ref{prop:pure}).

\smallskip\noindent\textbf{Related work.}
Hypothesis (H1) of B\'enilan and Tour\'e
\cite[Theorem~1.2]{BenilanToure} requires the magnitude of the flux
to tend to infinity with $|\xi|$, uniformly for bounded states.
With $\varphi(u)=u$, $A_\alpha(\xi)-f(u)=-f(u)$ for every $\xi\ge0$. For entropy and renormalized solutions see
\cite{BenilanWittbold,CarrilloDegenerate,OttoL1,ChenPerthame},
and for BV theories with linear growth or bounded flux see
\cite{AndreuCasellesMazon,CasellesFluxLimited,YangYuan}.
Wang, Wang and Yin \cite[Definition~2.1]{WangWangYin} assume convex
convection and one-sided traces of bounded diffusion fluxes.
Here no diffusion flux bound is assumed. On $0<\tau\le t\le T$
it follows from Theorem~\ref{thm:inverse-oleinik}.

For uniformly convex $C^2$ fluxes and $W^{2,\infty}$ data, Marcati
and Natalini \cite[Propositions~3.1--3.2, Theorem~3.3]{MarcatiNatalini}
identify the flux, prove entropy inequalities and obtain subsequential
local $L^p$ convergence to the entropy solution. They prove BV estimates,
and their full gradient bound depends on the initial slope
\cite[Proposition~2.1, Lemmas~2.2--2.3]{MarcatiNatalini}.
We work directly with the $C^{1,1}$ law \eqref{eq:Gamma}.
For Burgers flux their wave \cite[p.~622]{MarcatiNatalini} corresponds to
$1,-1$ and $\alpha=\sqrt{2\varepsilon}$ in Example~\ref{ex:traveling-wave}.
Nessyahu and Tassa \cite[Theorem~4.1 and (4.11)]{NessyahuTassa}
prove $L^1$ contraction for one-sided pseudo-viscosity. Quadratic growth
exceeds the linear growth in their consistency estimate
\cite[Proposition~4.3]{NessyahuTassa}.
For slope bounds and flux comparisons see
\cite[Section~5.1, Proposition~7.1]{TadmorTassa} and
\cite[Section~2]{BenilanDiaz}.

On decreasing profiles we obtain the scaled $3$-Laplacian
$(\alpha^2/2)\partial_x(|v_x|v_x)$. For two-sided flows see
\cite{MatsumuraNishihara1994,LiuSemigroup,YoshidaMulti}.
Clutterbuck \cite[Section~8.2]{Clutterbuck} used translated steps as
gradient barriers under strict parabolicity. Andrews and Clutterbuck
\cite{AndrewsClutterbuck} obtained optimal moduli of continuity for
periodic solutions of $u_t=a(u_x)u_{xx}$. For periodic $3$-Laplacian flow,
their gradient bound following \cite[Theorem~2.2, pp.~358--359]{ACtime},
with $\widehat t=\alpha^2t/2$, gives the short-time constant
$c_0=(3/32)^{1/3}$ in \eqref{eq:inverse-oleinik-sharp-longtime}.

Zero sets encode the relative positions of solution graphs
\cite{Angenent,GilettiMatano}. Kim \cite[Theorem~4]{KimGeometric}
compares a bounded solution with a fundamental solution in this way.
For a decreasing step orbit $w$ the speed $f'(w)$ generally depends
nonlocally on $q=-w_x$. We therefore compare states directly by the
single-crossing property of Proposition~\ref{prop:crossing}.

After the preliminaries, Sections~\ref{sec:selected}--\ref{sec:limit}
prove (A)--(D) in order. Section~\ref{sec:conclusion} summarizes the results for \eqref{eq:model} and lists open questions.

\section{Preliminaries}\label{sec:structure}

\subsection{Notation}\label{subsec:notation}
Set $z_\pm=\max\{\pm z,0\}$ and $\sgn(0)=0$. Write $\mathbf1_E$ for the
indicator of $E$.
For $w\in BV_{\rm loc}(\R)$ write
\begin{equation}\label{eq:BV-notation}
 D_xw=p_w\,dx+D_x^sw,\qquad p_w:=\frac{d(D_xw)^{\mathrm{ac}}}{d\mathcal L^1},
\end{equation}
where $D_x^sw$ is singular with respect to Lebesgue measure $\mathcal L^1$.
For a signed measure $\mu=\mu^+-\mu^-$ in Jordan form, $|\mu|=\mu^++\mu^-$.
We write $\perp$ for mutual singularity and
$\stackrel{*}{\rightharpoonup}$ for weak-* convergence of measures.
Set $\TV(w;I)=|D_xw|(I)$ and $\TV(w)=\TV(w;\R)$.
Here $BV(\R)$ consists of locally BV functions of finite total
variation, allowing nonzero end states.

For a translation-invariant $L^1$ contraction $P$,
\[\|(Pw)(\cdot+h)-Pw\|_1\le\|w(\cdot+h)-w\|_1\le |h|\TV(w),
\]
so $P$ is total-variation diminishing (TVD).
If $P$ preserves order, it preserves monotonicity.

We write $v(t)=v(\cdot,t)$ and denote spatial
$L^r(\R)$ norms by $\|\cdot\|_r$.
Set $\mathcal Q_{\tau,T}=(\tau,T)\times\R$ and
$\mathcal Q_T=\mathcal Q_{0,T}$.
Integrals without an explicit domain are taken over
$\R$ or the space--time strip under consideration.

For a bounded profile $w$, let
$I_w=[\operatorname*{ess\,inf}w,\operatorname*{ess\,sup}w]$.
For a compact interval $I$, define
$K_f(I)=\max_I|f''|$ and
$K_f^+(I)=\max_I(f'')_+$.
Finally, we write $\log_+r=\max\{0,\log r\}$ for $r>0$.

Fix an even $\omega\in C_c^\infty(\R)$ of unit mass, supported on
$[-1,1]$ and positive on $(-1,1)$. Set
$\omega_\rho(r)=\rho^{-1}\omega(r/\rho)$,
$m_\omega=\int |r|\omega(r)\,dr$ and $c_\omega=\|\omega'\|_1$. Write $\chi_R(x)=\chi(x/R)$, where
$\chi\in C_c^\infty(\R)$, $0\le\chi\le1$, $\chi=1$ on $[-1,1]$ and
$\operatorname{supp}\chi\subset[-2,2]$.
For a nonnegative $\zeta\in C_c^\infty(0,1)$ of unit mass let
\[
 \begin{gathered}
 (\beta_\varepsilon^+)''(r)=\varepsilon^{-1}\zeta(r/\varepsilon),\qquad
 \beta_\varepsilon^+(0)=(\beta_\varepsilon^+)'(0)=0,\\
 \beta_\varepsilon^-(r)=\beta_\varepsilon^+(-r),\qquad
 \beta_\varepsilon^a=\beta_\varepsilon^++\beta_\varepsilon^- .
 \end{gathered}
\]
These functions approximate $r_+,r_-,|r|$, with derivatives converging pointwise to
 $\mathbf1_{\{r>0\}}$, $-\mathbf1_{\{r<0\}}$ and $\sgn r$, respectively.
 Each approximation $\beta$ satisfies
\begin{equation}\tag{$\beta$}\label{eq:beta}
 |\beta'|\le1,\qquad
 0\le |r|\beta''(r)\le C\mathbf1_{\{0<|r|<\varepsilon\}}
        \longrightarrow0 \quad (r\in\R).
\end{equation}

The following lemma justifies the chain rule for
weakly differentiable solutions, which is used
in the subsequent entropy estimates.

\begin{lemma}\label{lem:time-chain}
Let $\eta'$ be Lipschitz and $\eta''$ continuous except at finitely
many levels, where we may assign it any finite values.
If $z\in L^2(0,T;H^1(\R))$, $z_t\in L^2(0,T;H^{-1}(\R))$ and
$\eta(0)=\eta'(0)=0$, then in distributions in time
\[
 \frac{d}{dt}\int_\R\eta(z)=\langle z_t,\eta'(z)\rangle .
\]
Locally on a space--time cylinder, let $a\in\{2,3\}$ and $a'=a/(a-1)$.
If $z,z_x\in L^a_{\rm loc}$, $F_{\rm loc},b\in L^{a'}_{\rm loc}$ and
$z_t=\partial_x F_{\rm loc}+b$, then without normalization at zero
\[
 \partial_t\eta(z)=\partial_x(\eta'(z)F_{\rm loc})
 -\eta''(z)z_xF_{\rm loc}+\eta'(z)b
 \quad\text{in distributions}.
\]
For bounded $z$ the conditions on $\eta$ need only hold on a closed
interval containing its range.
\end{lemma}

\begin{proof}
On interior time intervals the Steklov average
$z^h(t)=h^{-1}\int_t^{t+h}z(s)\,ds$ has derivative
$(z(t+h)-z(t))/h$ in $L^2$ globally in space or $L^a$ locally.
The ordinary time chain rule applies. In the global case the normalization
and Lipschitz continuity of $\eta'$ make $z\mapsto\int\eta(z)$ a $C^1$
functional on $L^2$. On an interior cylinder $J\times I$ we test the
averaged equation with $\eta'(z^h)\phi$, $\phi\in C_c^\infty(J\times I)$,
by density in $L^a(J;W^{1,a}_0(I))$.

The averages converge strongly in the stated spaces. In the gradient
$\eta''(z^h)z_x^h$ we may replace $z_x^h$ by $z_x$ by strong $L^a$
convergence ($a=2$ globally). Since $z_x=0$ a.e.\ on each exceptional
level, dominated convergence along a.e.\ convergent subsequences
applies to the remaining factor times $z_x$. Both $\eta'(z^h)$
and its gradient thus converge strongly in $L^a$, as needed for
the two duality pairings.
\end{proof}

\subsection{Data and constitutive structure}\label{subsec:data}
Fix $v_\pm\in\R$ and a smooth profile $\bar v$ taking values between them,
equal to $v_-$ near $-\infty$ and $v_+$ near $+\infty$. Assume
\begin{equation}\label{eq:data}
 v_0-\bar v\in L^1(\R),
 \qquad v_0\in L^\infty(\R)\cap BV(\R),
 \qquad f\in C^2(\R).
\end{equation}
Put $V_0=\TV(v_0)$ and $\mu_-=(D_xv_0)^-(\R)=(V_0+v_--v_+)/2$.
If $w$ has the same end states and $\TV(w)\le V_0$, then
\begin{equation}\label{eq:mass-bv}
 \int (p_w)_-\,dx\le (D_xw)^-(\R)
   =\tfrac12(\TV(w)+v_--v_+)\le\mu_- .
\end{equation}
The first inequality is an equality when $D_x^sw\ge0$.

Translation by $-\bar v$ identifies $\mathcal X_{\bar v}=\bar v+L^1$
with $L^1$. In $\bar v+L^r$, affine convergence means $\|u_n-u\|_r\to0$.
On bounded ranges, affine $L^1$ convergence implies affine $L^2$ convergence.
For $u\in\mathcal X_{\bar v}\cap BV$, finite variation and $u-\bar v\in L^1$
force the traces at $\pm\infty$ to be $v_\pm$.

The dense set $\mathcal D_0=\bar v+C_c^\infty(\R)$ provides strict BV
approximations:  $\|u_n-u\|_1\to0$ and
$\TV(u_n)\to\TV(u)$. Let $u_n$ be the convolution of $\omega_{1/n}$ with the function
equal to $u$ on $(-n,n)$ and to $v_\pm$ on the corresponding exterior
half-lines. Its two added jumps tend to zero. Convolution preserves
the range $I_u$ and cannot increase variation, so lower semicontinuity
yields the claimed convergence.

Bounds on $f'$ and $f''$ are taken on $I_{v_0}$ or, for two
solutions, on a compact interval containing both ranges.
We call negative slopes compressive and positive slopes expansive,
regardless of the sign of $f''$. By \eqref{eq:Gamma}, the
nonnegative compression flux is
\[
 r_\alpha(p):=-A_\alpha(p)=\alpha^2\Gamma(p)=\tfrac{\alpha^2}2(p_-)^2 .
\]
Thus \eqref{eq:model} reads $v_t+\partial_x(f(v)+r_\alpha(v_x))=0$.
For convex $\eta\in C^2$ and $Q_\eta(z)=\int_0^z\eta'(r)f'(r)\,dr$,
smooth solutions satisfy
\[
 \partial_t\eta(v)+\partial_x\{Q_\eta(v)+\eta'(v)r_\alpha(v_x)\}
 =\eta''(v)v_xr_\alpha(v_x)
 =-\tfrac{\alpha^2}2\eta''(v)(v_x)_-^3\le0.
\]

\subsection{Viscous graphs with bounded derivative}
For $\nu,\Lambda>0$ put
\[
 \Gamma_\Lambda(p):=\int_p^0\min\{r_-,\Lambda\}\,dr,\qquad
 A_{\alpha,\nu,\Lambda}(p):=\nu p-\alpha^2\Gamma_\Lambda(p).
\]
Then $\Gamma_\Lambda\in C^{1,1}(\R)$, $\Gamma_\Lambda\uparrow\Gamma$
as $\Lambda\to\infty$, and
$\nu\le A_{\alpha,\nu,\Lambda}'\le\nu+\alpha^2\Lambda$.
A regularizing sequence has $\nu_j,\Lambda_j>0$, $\nu_j\to0^+$
and $\Lambda_j\to\infty$. With $q=p_-$ and $s=\min\{q,\Lambda\}$,
$\Gamma_\Lambda(p)=qs-s^2/2$ and
\begin{equation}\label{eq:PsiR2}
 \Psi_\Lambda(p):=-p\Gamma_\Lambda(p)
 =\begin{cases}
   q^3/2,&q\le\Lambda,\\
   \Lambda q^2-\Lambda^2q/2,&q>\Lambda.
  \end{cases}
\end{equation}
Since $\Gamma_\Lambda(p)\le q^2/2$, we have
\begin{equation}\label{eq:Gamma-Psi-root}
 \Gamma_\Lambda(p)\le \tfrac1{\sqrt2}\sqrt{\Psi_\Lambda(p)}\sqrt q,
 \qquad
 \Gamma_\Lambda(p)^{3/2}\le \tfrac1{\sqrt2}\Psi_\Lambda(p),
\end{equation}
and, for $|b|\le B_0$ and every $\varepsilon>0$, uniformly in $\Lambda$,
\begin{equation}\label{eq:Gamma-Psi-absorb}
 |b|\Gamma_\Lambda(p)
 \le \varepsilon\Psi_\Lambda(p)
    +C_{\varepsilon,B_0}\mathbf1_{\{b\ne0\}}.
\end{equation}
The first term dominates when $q\ge B_0/\varepsilon$, and
$\Gamma_\Lambda\le q^2/2$ controls the remaining range.

\section{The stationary problem and \texorpdfstring{$m$-$T$}{m-T}-accretivity}\label{sec:selected}

Fix $\bar v$, its end states and $\alpha>0$. For bounded BV  $u\in\mathcal X_{\bar v}$,
 let $r_u=r_\alpha(p_u)$.

\begin{definition}\label{def:entropy-graph}
A pair $(u,h)$ belongs to $\mathcal E_\alpha$ if
$u\in\mathcal X_{\bar v}\cap L^\infty\cap BV$, $h\in L^1(\R)$,
\begin{equation}\label{eq:entropy-graph-domain}
 (D_x^su)^-=0,\qquad r_u\in L^1(\R),\qquad
 h=\partial_x\{f(u)+r_u\}\quad\text{in }\mathcal D'(\R),
\end{equation}
and, for every $k\in\R$,
\begin{equation}\label{eq:stationary-entropy-graph}
 \partial_x\!\left[\sgn(u-k)\{f(u)-f(k)+r_u\}\right]
 \le \sgn(u-k)h
 \quad\text{in }\mathcal D'(\R).
\end{equation}
\end{definition}

For $u\in\mathcal D_0$ and $h=\partial_x(f(u)+r_u)$, we multiply this
identity by $(\beta_\varepsilon^a)'(u-k)$. Since $u_x r_u\le0$,
\eqref{eq:beta} yields \eqref{eq:stationary-entropy-graph} as $\varepsilon\downarrow0$.

For $\lambda,\nu,\Lambda>0$ let $J_\lambda^{\nu,\Lambda}g$ denote the
solution of
\begin{equation}\label{eq:regularized-resolvent}
 u+\lambda\partial_x\{f(u)+\alpha^2\Gamma_\Lambda(u_x)-\nu u_x\}=g
 \quad\text{on }\R .
\end{equation}

\begin{lemma}\label{lem:stationary-apriori}
Let $\lambda>0$, $g\in\mathcal D_0$, $0<\alpha\le\alpha_0$,
$0<\nu\le\nu_0$ and
$\Lambda>0$. There is a unique bounded solution
$u\in\mathcal X_{\bar v}\cap W^{2,\infty}_{\rm loc}(\R)$ of
\eqref{eq:regularized-resolvent} a.e., with
\begin{gather}
 \operatorname*{ess\,inf}g\le u\le\operatorname*{ess\,sup}g,
 \qquad \TV(u)\le\TV(g),\label{eq:stationary-max-tv}\\
 \|u-\bar v\|_2^2+\lambda\nu\int|u_x|^2
 +c\lambda\alpha^2\int\Psi_\Lambda(u_x)\le C_{\lambda,g,\bar v,\alpha_0,\nu_0}.
  \label{eq:stationary-energy}
\end{gather}
Here $c>0$ is numerical and the right-hand side is uniform for
common bounds on $\|g\|_\infty$, $\TV(g)$ and $\|g-\bar v\|_1$.
For two input functions $g_1,g_2$ and fixed $(\nu,\Lambda)$,
\begin{equation}\label{eq:fixed-contraction}
 \|(J_\lambda^{\nu,\Lambda}g_1-J_\lambda^{\nu,\Lambda}g_2)_\pm\|_1
 \le\|(g_1-g_2)_\pm\|_1 .
\end{equation}
\end{lemma}

\begin{proof}
Write $A=A_{\alpha,\nu,\Lambda}$ and truncate the argument of $f$
to $[m,M]=I_g$, obtaining $f_*$. On $(-n,n)$ containing the supports
of $g-\bar v,\bar v_x$, we shoot with the negative total flux $B$, solving
\[
 U'=A^{-1}(B+f_*(U)),\quad B'=(U-g)/\lambda,\quad
 U(-n)=v_-,\quad B(-n)=h_0 .
\]
The system is globally Lipschitz. For $h_0>K:=\|f_*\|_\infty+2n(M-m)/\lambda$,
$U'\ge A^{-1}(h_0-K)>0$ while $U\ge m$, hence throughout.
Similarly $h_0<-K$ implies $U'\le A^{-1}(h_0+K)<0$.
Thus $U(n)\to\pm\infty$ as $h_0\to\pm\infty$, and continuity
allows us to choose $U(n)=v_+$.
On each component of $\{U>M\}$, $f_*(U)$ is constant and $B'>0$.
Hence $A(U')$ and $U'$ are strictly increasing, ruling out an
interior maximum. On $\{U<m\}$, $B'<0$ rules out an interior minimum.
Both boundary values lie in $[m,M]$, so $m\le U\le M$.

For two solutions with equal boundary values, we test their difference
$w$ against $\beta'(w)$, $\beta=\beta_\varepsilon^\pm$.
The boundary terms vanish. By $A'\ge\nu$ and Young's inequality
the flux contribution is at most
$C\lambda\nu^{-1}\int\beta''(w)w^2\to0$ by \eqref{eq:beta},
with integrable majorant $C|w|$ for the integrand.
This proves \eqref{eq:fixed-contraction} on the interval.
Comparing $U$ with $\bar v$, whose datum is $\bar v+\lambda b_{\bar v}$
for $b_{\bar v}=\partial_x\{f(\bar v)-A(\bar v_x)\}$, we obtain
$\|u_n-\bar v\|_1\le\|g-\bar v\|_1+\lambda\|b_{\bar v}\|_1$
after extending $u_n=U$ by $\bar v$ outside $(-n,n)$.
The bound is uniform since $A'(p)\le\nu_0+\alpha_0^2|p|$.

Testing by $u_n-\bar v$, we bound the transport term by
$|P(v_+)-P(v_-)|+\|\bar v_x\|_1\|f(u_n)\|_\infty$ for $P'=f$.
Young's inequality and \eqref{eq:Gamma-Psi-absorb} with $b=\bar v_x$
bound the diffusion terms involving $\bar v_x$ by half of each
dissipation plus a constant, proving \eqref{eq:stationary-energy}.

For fixed parameters, $u_n$ and $B_n=A(u_{n,x})-f(u_n)$ are bounded
in $H^1$ on each compact interval for large $n$, since
$B_n'=(u_n-g)/\lambda$ and $A$ is Lipschitz.
Along a locally uniformly convergent subsequence,
$u_{n,x}=A^{-1}(B_n+f(u_n))\to A^{-1}(B+f(u))=u_x$
locally uniformly. The limit solves the equation and belongs to
$W^{2,\infty}_{\rm loc}$ by the Lipschitz continuity of $A^{-1}$.
Fatou's lemma preserves the global bounds.

For any solution in the stated class, we test the difference from
$\bar v$ with $\chi_R^2(u-\bar v)$. Since $u-\bar v\in L^2$ and
$\nu\le A'\le\nu+\alpha^2\Lambda$, Young's inequality absorbs the
terms involving $\chi_R\chi_R'$ with a uniformly bounded remainder.
Thus $\sup_{R\ge1}\|\chi_R u_x\|_2<\infty$ and $u_x\in L^2$.
The flux difference for two solutions now lies in $L^2$, so
the preceding $H^1$ contraction argument using $\beta'(w)$
 proves \eqref{eq:fixed-contraction}
and uniqueness on the line. Uniqueness implies commutation with
translations, hence TVD by Section~\ref{subsec:notation}.
\end{proof}

By \eqref{eq:fixed-contraction} and density, $J_\lambda^{\nu,\Lambda}$
extends uniquely to an order-preserving contraction on $\mathcal X_{\bar v}$.
The next estimate ensures convergence.

\begin{lemma}\label{lem:stationary-crossparam}
Fix $\lambda,\alpha,\nu_0>0$. Let
$u_i=J_\lambda^{\nu_i,\Lambda_i}g_i$, $0<\nu_i\le\nu_0$,
$g_i\in\mathcal X_{\bar v}\cap L^\infty\cap BV$ $(i=1,2)$,
with common bounds on $\|g_i\|_\infty,\TV(g_i),\|g_i-\bar v\|_1$.
Then
\begin{equation}\label{eq:stationary-crossparam-general}
 \|u_1-u_2\|_1
 \le \|g_1-g_2\|_1
 +C\left(\lambda|\nu_1-\nu_2|
          +\frac1{\min\{\Lambda_1,\Lambda_2\}}\right)^{1/2},
\end{equation}
where $C$ is independent of $\nu_i,\Lambda_i$ and uniform for bounded $\alpha$.
\end{lemma}

\begin{proof}
By \eqref{eq:fixed-contraction} and strict BV approximation, it suffices
to consider $g_i\in\mathcal D_0$. By Lemma~\ref{lem:stationary-apriori},
bounds $M_0,V$ on $\|g_i\|_\infty,\TV(g_i)$ hold also for $u_i$, and
$\lambda\alpha^2\int\Psi_{\Lambda_i}(u_{i,x})\le C_E$ uniformly.

Assume $\nu_1\le\nu_2$,
$\Lambda_1\le\Lambda_2$ and set
$A_i=A_{\alpha,\nu_i,\Lambda_i}$, $\delta A=A_2-A_1$.
Since $\Gamma_\Lambda$ is nondecreasing in $\Lambda$ and vanishes on $[0,\infty)$,
\begin{equation}\label{eq:stationary-Delta-sign}
 p\,\delta A(p)\ge0,\qquad
 |\delta A(p)|\le(\nu_2-\nu_1)|p|
  +\alpha^2\{\Gamma_{\Lambda_2}(p)-\Gamma_{\Lambda_1}(p)\}.
\end{equation}

Set $z=u_1(x)-u_2(y)$, $\Delta g=g_1(x)-g_2(y)$,
$p_1=u_{1,x}(x)$ and $p_2=u_{2,y}(y)$.
The derivative $\partial_\parallel=\partial_x+\partial_y$ sends $z$
to $p_1-p_2$ and annihilates $\omega_\rho(x-y)$. Subtracting the
equations yields
\[
 z-\Delta g=\lambda\partial_\parallel
 \{A_1(p_1)-A_1(p_2)-f(u_1)+f(u_2)\}
 -\lambda\partial_y\delta A(p_2).
\]
For $\beta=\beta_\varepsilon^a$ we test with
$\beta'(z)\omega_\rho(x-y)\chi_R((x+y)/2)$. Terms from differentiating
the cutoff are $O(R^{-1})$ uniformly in $\varepsilon$ for fixed
parameters, since $A_i(p_k)\in L^1$ by linear growth and TVD,
and $\iint|z|\omega_\rho\le\|u_1-u_2\|_1+\rho V$.
As $R\to\infty$, integration by parts and monotonicity give
\[
 I_{A_1}
 =-\lambda\iint\beta''(z)(p_1-p_2)
   \{A_1(p_1)-A_1(p_2)\}\omega_\rho\le0,
\]
while integration in $y$ with $\partial_y z=-p_2$ yields
\[
 I_{\delta A}
 =-\lambda\iint\beta''(z)p_2\,\delta A(p_2)\omega_\rho
 +\lambda\iint\beta'(z)\delta A(p_2)\partial_y\omega_\rho
 \le\frac{\lambda c_\omega}{\rho}\|\delta A(u_{2,x})\|_1,
\]
by \eqref{eq:stationary-Delta-sign}. The transport term is bounded by
$C\iint |z|\beta''(z)(|p_1|+|p_2|)\omega_\rho$ and vanishes as
$\varepsilon\downarrow0$ by \eqref{eq:beta} and TVD.

 As $\varepsilon\to0^+$,
$|\beta'|\le1$ gives
\[
 \iint|u_1(x)-u_2(y)|\omega_\rho
 \le\iint|g_1(x)-g_2(y)|\omega_\rho
   +\frac{\lambda c_\omega}{\rho}\|\delta A(u_{2,x})\|_1 .
\]
By the BV translation estimate each integral differs from the corresponding $L^1$ norm by
at most $m_\omega\rho V$. For $q=p_-\le\Lambda_1$ both cutoffs
agree. Otherwise $\Gamma_{\Lambda_2}-\Gamma_{\Lambda_1}\le
\Psi_{\Lambda_2}/q\le\Psi_{\Lambda_2}/\Lambda_1$.
Thus $\lambda\|\delta A(u_{2,x})\|_1\le\lambda V(\nu_2-\nu_1)+C_E/\Lambda_1$ and
\begin{equation}\label{eq:stationary-crossparam-rho}
 \|u_1-u_2\|_1
 \le \|g_1-g_2\|_1
 +C\left\{\rho+
 \frac{\lambda(\nu_2-\nu_1)+\Lambda_1^{-1}}{\rho}\right\}
 \qquad(\rho>0).
\end{equation}

We compare both solutions with $J_\lambda^{\max_i\nu_i,\max_i\Lambda_i}g_2$.
Both parameter pairs are now ordered. Taking
$\rho=(\lambda|\nu_1-\nu_2|+1/\min_i\Lambda_i)^{1/2}$
in \eqref{eq:stationary-crossparam-rho} and adding proves
\eqref{eq:stationary-crossparam-general}.
\end{proof}

To exclude cancellation of slope measures, we establish mutual singularity
of their positive and negative limits.
\begin{theorem}\label{thm:stationary-range}
Fix $\lambda>0$. For (i)--(iv) let $g\in\mathcal X_{\bar v}\cap L^\infty\cap BV$.

\textup{(i)} For $\nu,\Lambda>0$, $J_\lambda^{\nu,\Lambda}g$ is the unique
bounded $u\in\mathcal X_{\bar v}\cap W^{2,\infty}_{\rm loc}$
satisfying \eqref{eq:regularized-resolvent} a.e.
Its derivative lies in $L^2$ and \eqref{eq:stationary-max-tv} holds.

\textup{(ii)} As $\nu\downarrow0$ and $\Lambda\to\infty$,
$J_\lambda^{\nu,\Lambda}g\to J_\lambda^\alpha g$ in $\mathcal X_{\bar v}$ along every path.

\textup{(iii)} For $u=J_\lambda^\alpha g$, $h=(g-u)/\lambda$,
\begin{equation}\label{eq:exact-resolvent}
 u+\lambda h=g,\quad (u,h)\in\mathcal E_\alpha,
  \quad u\in I_g\ \text{a.e.},\qquad \TV(u)\le\TV(g).
\end{equation}

\textup{(iv)} For $u_j=J_\lambda^{\nu_j,\Lambda_j}g$ along any regularizing sequence,
\begin{equation}\label{eq:stationary-flux-strong}
 \alpha^2\Gamma_{\Lambda_j}(u_{j,x})\to r_u
 \ \text{in }L^1(\R),
 \qquad
 (u_{j,x})_-\to(p_u)_-
 \ \text{in }L^2(\R).
\end{equation}

\textup{(v)} The maps $J_\lambda^\alpha$ extend uniquely to order-preserving
$L^1$ contractions on $\mathcal X_{\bar v}$, where (ii) holds for every input.

\textup{(vi)} For $J=J^{\nu,\Lambda}$ or $J=J^\alpha$ and every $g\in\mathcal X_{\bar v}$,
\begin{equation}\label{eq:limiting-resolvent-identity}
 J_\lambda g=J_\mu\!\left(\tfrac\mu\lambda g+
             (1-\tfrac\mu\lambda)J_\lambda g\right)
  \qquad(\lambda,\mu>0).
\end{equation}
\end{theorem}

\begin{proof}
We prove (i) and (ii), then use the strong convergence in (iv)
to establish (iii). We conclude with (v) and (vi).

\emph{Step 1,  (i)--(ii).}
For fixed $\nu,\Lambda$, strict BV approximation of $g$ and
\eqref{eq:fixed-contraction} give convergence in $\mathcal X_{\bar v}$.
Steps~3--4 of Lemma~\ref{lem:stationary-apriori} apply with uniformly
bounded approximating data. Local uniform convergence of the fluxes identifies the derivative
of the limiting state, and comparison ensures uniqueness.
Lemma~\ref{lem:stationary-crossparam} with $g_1=g_2=g$ now gives
the Cauchy criterion across all regularizing sequences.

\emph{Step 2, (iv).}
Set $p_j=u_{j,x}$, $\mathcal R_j=\alpha^2\Gamma_{\Lambda_j}(p_j)$
and $\Pi_j=\mathcal R_j-\nu_jp_j$.
The total flux $F_j=f(u_j)+\Pi_j$ has derivative $(g-u_j)/\lambda\in L^1$.
Since $p_j\in L^1$, along some $x_k\to-\infty$ we have $p_j(x_k)\to0$.
As $u_j(-\infty)=v_-$, this fixes the integration constant in
\begin{equation}\label{eq:stationary-primitive}
 f(u_j(x))+\Pi_j(x)
 =f(v_-)+\frac1\lambda\int_{-\infty}^x\{g(y)-u_j(y)\}\,dy.
\end{equation}
By (ii), $F_j$ converges uniformly and
$\|f(u_j)-f(u)\|_1\le L_f\|u_j-u\|_1\to0$, with $L_f=\max_{I_g}|f'|$.
Thus $\Pi_j\to\Pi$ locally in $L^1$ and $\Pi\ge0$ since
$\|(\Pi_j)_-\|_1\le\nu_j\TV(g)$. Also
\begin{equation}\label{eq:J-BV}
 \TV(\Pi_j)\le\lambda^{-1}\|g-u_j\|_1
  +L_f\TV(g),
\end{equation}
so $\Pi_j(-\infty)=0$ implies a uniform bound on $\|\Pi_j\|_\infty$.
If $(p_j)_-\ge\Lambda_j$, then
$\Pi_j\ge\mathcal R_j\ge\alpha^2\Lambda_j^2/2$.
Hence for large $j$, $(p_j)_-\le\Lambda_j$ everywhere and
$\Gamma_{\Lambda_j}(p_j)=\Gamma(p_j)$.

To control the tails, put $\delta_j=\|u_j-u\|_1/\lambda$ and
$e_j^*=L_f|u_j-u|+\nu_j|p_j|$.
By \eqref{eq:stationary-primitive}, $|\mathcal R_j-\Pi|\le\delta_j+e_j^*$.
Also $\|\sqrt{\mathcal R_j}\|_1\le\alpha\TV(g)/\sqrt2$, and the same holds for
$\sqrt{\Pi}$ by local convergence and Fatou's lemma. Thus
\[
 (|\mathcal R_j-\Pi|-e_j^*)_+
 \le\min\{\delta_j,|\mathcal R_j-\Pi|\}
 \le\sqrt{\delta_j}(\sqrt{\mathcal R_j}+\sqrt{\Pi}).
\]
Since $\|e_j^*\|_1\to0$, we have $\mathcal R_j\to\Pi$ in $L^1(\R)$.
The inequality $|\sqrt a-\sqrt b|^2\le |a-b|$ for $a,b\ge0$ gives
$(p_j)_-\to q:=\sqrt{2\Pi}/\alpha$ in $L^2(\R)$.

It remains to exclude cancellation. Along a subsequence let
$(p_j)_+\,dx\stackrel{*}{\rightharpoonup}\mu^+$ and
$|D_x\Pi_j|\stackrel{*}{\rightharpoonup}\theta$ as finite measures,
using TVD and \eqref{eq:J-BV}. At a Lebesgue point $x$ of $\Pi$
with $\Pi(x)=c>0$ and $\theta(\{x\})=0$, choose a closed interval
$K$ centered at $x$ with $\theta(K)<c/4$ and average of $\Pi$
greater than $3c/4$. For large $j$ the average of $\Pi_j$ exceeds
$2c/3$ and $\TV(\Pi_j;K)<c/3$, by local $L^1$ convergence and the upper limit inequality on compact sets. Thus the continuous function $\Pi_j$ is positive
throughout $K$. There $(p_j)_+=0$, so $x\notin\operatorname{supp}\mu^+$.
Since $\theta$ has at most countably many atoms, $q=0$ a.e. on
$\operatorname{supp}\mu^+$. Hence
\[
 D_xu=\mu^+-q\,dx,\qquad \mu^+\ge0,\qquad \mu^+\perp q\,dx
\]
is the Jordan decomposition. In particular $(D_x^su)^-=0$,
$q=(p_u)_-$ and $\Pi=r_u\in L^1$. This proves
\eqref{eq:stationary-flux-strong}.

\emph{Step 3, (iii).}
We multiply the flux equation by $(\beta_\varepsilon^a)'(u_j-k)$.
Since $p_j\Pi_j\le0$, only the transport error needs control.
By \eqref{eq:beta} it is bounded by
$C|p_j|\mathbf1_{\{0<|u_j-k|<\varepsilon\}}$ and vanishes in $L^1$
for fixed $j$ by TVD and dominated convergence.
With $h_j=(g-u_j)/\lambda$ we obtain
\[
 \partial_x\!\left[\sgn(u_j-k)\{f(u_j)-f(k)+\Pi_j\}\right]
 \le \sgn(u_j-k)h_j.
\]
By \eqref{eq:stationary-primitive}, $F_u=f(u)+r_u\in W^{1,1}_{\mathrm{loc}}$
with $F_u'=h$. On $\{u=k\}$, BV locality \cite[Proposition~3.92(a)]{AFP}
gives $p_u=r_u=0$ a.e., hence $F_u=f(k)$ and, by Sobolev locality,
$h=0$ a.e. Off this set the signs converge a.e.\ along a subsequence.
Since the factors multiplying them converge in $L^1_{\mathrm{loc}}$
and their limits vanish on the level set, we obtain
\eqref{eq:stationary-entropy-graph} for every $k$. Thus
$(u,h)\in\mathcal E_\alpha$. The range and TV bounds pass to the limit.

\emph{Step 4, (v).}
Passing to the limit in \eqref{eq:fixed-contraction} yields
\begin{equation}\label{eq:limiting-resolvent-contraction}
 \|(J_\lambda^\alpha g-J_\lambda^\alpha\widehat g)_\pm\|_1
 \le\|(g-\widehat g)_\pm\|_1.
\end{equation}

Density extends $J_\lambda^\alpha$ to $\mathcal X_{\bar v}$.
Replacing $g$ by $g_n\in\mathcal D_0$ costs at most
$2\|g-g_n\|_1$ in (ii), proving convergence for every input.

\emph{Step 5, (vi).}
For bounded BV data, $u=J_\lambda^{\nu,\Lambda}g$ solves
\eqref{eq:regularized-resolvent} also at $\mu$ with bounded BV input
$(\mu/\lambda)g+(1-\mu/\lambda)u$. Uniqueness gives
\eqref{eq:limiting-resolvent-identity} and contraction extends it to
$\mathcal X_{\bar v}$. Replacing $u$ in the new input by $J_\lambda^\alpha g$
costs at most $|1-\mu/\lambda|\,\|u-J_\lambda^\alpha g\|_1\to0$.
Convergence at fixed input gives the limiting identity.
\end{proof}

\begin{definition}\label{def:limiting-operator}
Define $\mathcal B_\alpha=\mathcal B_{\alpha,\bar v}\subset
\mathcal X_{\bar v}\times L^1$ by $(u,h)\in\mathcal B_\alpha$ if
$u=J_\lambda^\alpha(u+\lambda h)$ for some $\lambda>0$, equivalently
for every $\lambda>0$ by \eqref{eq:limiting-resolvent-identity}.
Translation of $u$ by $-\bar v$ identifies this graph with a subset
of $L^1\times L^1$.
\end{definition}

\begin{definition}\label{def:T-accretive}
A graph $\mathcal B$ is $T$-accretive if for all
$(u,h),(w,\widehat h)\in\mathcal B$ and $\lambda>0$,
\[
 \|(u-w)_+\|_1\le\|(u-w+\lambda(h-\widehat h))_+\|_1 .
\]
It is $m$-$T$-accretive if, in addition, $I+\lambda\mathcal B$
has full range for every $\lambda>0$.
\end{definition}

\begin{theorem}
\label{thm:m-accretive}
For $f\in C^2(\R)$ and $\alpha>0$, $\mathcal B_\alpha$ is
$m$-$T$-accretive with dense domain in $\mathcal X_{\bar v}$.
Its negative generates an order-preserving $L^1$ contraction
semigroup $S^\alpha$. For every $v_0\in\mathcal X_{\bar v}$ and $T>0$,
\begin{equation}\label{eq:CL-formula}
 S_t^\alpha v_0
 =\lim_{n\to\infty}
 \left(I+\tfrac tn\mathcal B_{\alpha}\right)^{-n}v_0
  \quad\text{in }C([0,T];\mathcal X_{\bar v}).
\end{equation}
\end{theorem}

\begin{proof}
Definition~\ref{def:limiting-operator} gives full range, and
\eqref{eq:limiting-resolvent-contraction} gives $T$-accretivity.
For $u\in\mathcal D_0$, $h=\partial_x(f(u)+r_\alpha(u_x))$ is
compactly supported and Lipschitz since $f',r_\alpha'$ are locally
Lipschitz. For $\Lambda_j>\|(u_x)_-\|_\infty$,
$\Gamma_{\Lambda_j}(u_x)=\Gamma(u_x)$, so
$u=J_\lambda^{\nu_j,\Lambda_j}(u+\lambda h-\lambda\nu_j u_{xx})$
with bounded BV input. Dropping the last term costs at most
$\lambda\nu_j\|u_{xx}\|_1\to0$, whence $u=J_\lambda^\alpha(u+\lambda h)$
by Theorem~\ref{thm:stationary-range}. Thus $D(\mathcal B_\alpha)$
contains the dense set $\mathcal D_0$. The Crandall--Liggett theorem
\cite{CrandallLiggett,BenilanCrandall} gives \eqref{eq:CL-formula}.
\end{proof}
In particular, for each $v_0\in\mathcal X_{\bar v}$,
the semigroup defines a unique global evolution
$v^\alpha(t)=S_t^\alpha v_0$ in
$C([0,\infty);\mathcal X_{\bar v})$.
Moreover, for any $v_0,w_0\in\mathcal X_{\bar v}$,
\[
\|S_t^\alpha v_0-S_t^\alpha w_0\|_{L^1(\R)}
\le
\|v_0-w_0\|_{L^1(\R)},
\qquad t\ge0.
\]
Thus, the CAN-$\alpha$ equation is globally
well-posed in the semigroup sense, with
continuous dependence on initial data.

\begin{proposition}\label{prop:stationary-bv}
The BV part of the graph satisfies
\begin{equation}\label{eq:graph-bv}
 \mathcal E_\alpha
  =\mathcal B_\alpha\cap
    [(\mathcal X_{\bar v}\cap L^\infty\cap BV)\times L^1],
 \qquad
 \mathcal B_\alpha=\overline{\mathcal E_\alpha},
\end{equation}
where the closure is taken in $\mathcal X_{\bar v}\times L^1(\R)$.
\end{proposition}

\begin{proof}
For a pair $(u,h)\in(\mathcal X_{\bar v}\cap L^\infty\cap BV)\times L^1$
satisfying \eqref{eq:entropy-graph-domain}, let $F=f(u)+r_u$. Since
$F-f(\bar v)\in W^{1,1}(\R)$, we use the continuous representative
$F(x)=f(v_-)+\int_{-\infty}^x h$, with $F(+\infty)=f(v_+)$.
In particular, $F\ge f(u^\pm)$ at both traces.

\emph{Step 1. }
For $(u,h)\in\mathcal E_\alpha$, every jump is upward by
\eqref{eq:entropy-graph-domain}, so $u^-<u^+$. For $u^-<a<u^+$ the sign of $u-a$
changes from negative to positive at the jump. The left side of
\eqref{eq:stationary-entropy-graph} with $k=a$ has an atom of
coefficient $2(F-f(a))$, whereas the right side has no atom.
Hence $F\le f(a)$ in the open interval. By continuity,
\begin{equation}\label{eq:contact-jump}
 F\le f(a)\quad(u^-\le a\le u^+),\qquad F=f(u^-)=f(u^+).
\end{equation}
We integrate \eqref{eq:stationary-entropy-graph} in $dk/2$ over
$[-K,K]$ with $K>\|u\|_\infty$. By Fubini's theorem on compact test supports,
$D_x(uF-P(u))\le uh\,dx$, where $P'=f$.
By $D_x(uF)=F D_xu+uh\,dx$ and the BV chain rule
\cite[Theorem~3.96]{AFP}, the Cantor part satisfies
$(F-f(\widetilde u))D^cu\le0$. Here $D^cu$ is the Cantor part of $D_xu$ and
$\widetilde u$ is the precise representative off the jump set.
There $F\ge f(\widetilde u)$ by continuity of $F$ and approximate
continuity of $u$. As $D^cu$
does not charge the jump set, $F-f(\widetilde u)$ specifies the
representative of $r_u$ used in integration against $D^cu$.
Since $D^cu\ge0$ by \eqref{eq:entropy-graph-domain},
\begin{equation}\label{eq:contact-cantor}
 (F-f(\widetilde u))D^cu=0 .
\end{equation}

We call \eqref{eq:contact-jump} and \eqref{eq:contact-cantor} the contact conditions.

\emph{Step 2. }
Let $\mathcal C_\alpha$ consist of the pairs considered at the
start of the proof that satisfy both contact conditions. Take
$(u,h),(v,\widehat h)\in\mathcal C_\alpha$ with total fluxes
$F_1,F_2$ and put $w=u-v$, $Z=F_1-F_2$. Let $L_f$ bound $|f'|$
on the convex hull of both ranges enlarged by one on each side. Set
$S_\varepsilon=(\beta_\varepsilon^+)'$ for $0<\varepsilon<1$.
Since $Z(\pm\infty)=0$,
\[
 \int S_\varepsilon(w)(h-\widehat h)\,dx=-\int Z\,dD_x S_\varepsilon(w).
\]
Write $D^d$ for the sum of the absolutely continuous and Cantor
parts. Off the two countable jump sets use $r_u=F_1-f(\widetilde u)$
and $r_v=F_2-f(\widetilde v)$. The monotonicity of $-r_\alpha$ gives
$(r_u-r_v)(p_u-p_v)\le0$. By \eqref{eq:contact-cantor},
\[
 (r_u-r_v)(D^cu-D^cv)=-r_vD^cu-r_uD^cv\le0 .
\]
Since $D^d S_\varepsilon(w)=S_\varepsilon'(\widetilde w)D^dw$
and $|f(\widetilde u)-f(\widetilde v)|\le L_f|\widetilde w|$, we have
\[
 Z D^d S_\varepsilon(w)\le
 CL_f\mathbf1_{\{0<\widetilde w<\varepsilon\}}|D^dw| .
\]
The upper bound tends to zero in total mass by dominated convergence.

At a jump, write $[b]=b^+-b^-$. If $[S_\varepsilon(w)]>0$, choose
$a\in(0,\varepsilon)\cap(w^-,w^+)$. Then
$u^-<v^-+a\le v^++a<u^+$, so \eqref{eq:contact-jump} gives
$F_1\le f(v^++a)\le F_2+L_f\varepsilon$. If $[S_\varepsilon(w)]<0$,
choose $a\in(0,\varepsilon)\cap(w^+,w^-)$. Now
$v^-<u^--a\le u^+-a<v^+$ and $F_2\le F_1+L_f\varepsilon$. In both cases
\[
 Z[S_\varepsilon(w)]\le L_f\varepsilon|[S_\varepsilon(w)]|.
\]
At each jump $\varepsilon|[S_\varepsilon(w)]|\to0$ and
$\varepsilon|[S_\varepsilon(w)]|\le C|[w]|$. Since
$\sum|[w]|\le\TV(w)$, dominated convergence gives
$\limsup_{\varepsilon\to0^+}\sum Z[S_\varepsilon(w)]\le0$.
Thus $\int_{\{u>v\}}(h-\widehat h)\,dx\ge0$. Integrating $w+\lambda(h-\widehat h)$
over this set gives $T$-accretivity of $\mathcal C_\alpha$.

\emph{Step 3.}
For $(u,h)\in\mathcal C_\alpha$ fix $\lambda>0$. By density choose
$g_n\in\mathcal D_0$ with $\|g_n-g\|_1\to0$ for $g=u+\lambda h$.
By \eqref{eq:exact-resolvent} and Step~1, the resolvent pairs for
$g_n$ belong to $\mathcal E_\alpha\subset\mathcal C_\alpha$.
Comparison in both orders gives
$\|u-J_\lambda^\alpha g_n\|_1\le\|g-g_n\|_1$. Thus
$\mathcal C_\alpha\subset\mathcal B_\alpha$. Conversely, for
any $(u,h)\in\mathcal B_\alpha$ the same approximation gives
$J_\lambda^\alpha g_n\to u$ and
$(g_n-J_\lambda^\alpha g_n)/\lambda\to h$ by contraction.
This proves the closure assertion since $\mathcal B_\alpha$ is closed.

\emph{Step 4. }
Let $(u,h)\in\mathcal B_\alpha$ with $u$ bounded and of finite
variation. Choose $h_n\in C_c^\infty$ converging to $h$ in $L^1$
and $\lambda_n\to0^+$ so that $\lambda_n\TV(h_n)\to0$. Set
\[
 g_n=u+\lambda_n h_n,\quad u_n=J_{\lambda_n}^\alpha g_n,\quad
 k_n=(g_n-u_n)/\lambda_n .
\]
By \eqref{eq:exact-resolvent}, $(u_n,k_n)\in\mathcal E_\alpha$.
Since $u=J_{\lambda_n}^\alpha(u+\lambda_n h)$, contraction gives
\[
 \|u_n-u\|_1\le\lambda_n\|h_n-h\|_1,\qquad
 \|k_n-h\|_1\le2\|h_n-h\|_1 .
\]
Since $\|h_n\|_\infty\le\TV(h_n)$, the $u_n$ are uniformly bounded.
Moreover, $\TV(u_n)\le\TV(u)+\lambda_n\TV(h_n)$, so lower
semicontinuity gives $\TV(u_n)\to\TV(u)$. It follows that
$(D_xu_n)^\pm\stackrel{*}{\rightharpoonup}(D_xu)^\pm$.
Any simultaneous subsequential limits have difference
$D_xu$, so they dominate the respective Jordan parts, while the sum
of their masses is at most $\TV(u)$.

The primitives $F_n=f(v_-)+\int_{-\infty}^x k_n$ converge uniformly to
$F=f(v_-)+\int_{-\infty}^x h$. Thus $r_{u_n}\to r=F-f(u)\ge0$
in $L^1_{\mathrm{loc}}$ and $q_n:=\sqrt{2r_{u_n}}/\alpha\to
q:=\sqrt{2r}/\alpha$ in $L^2_{\mathrm{loc}}$. Since
$(u_n,k_n)\in\mathcal E_\alpha$, we have $(D_xu_n)^-=q_n\,dx$.
The measure convergence therefore gives $(D_xu)^-=q\,dx$.
In particular $q\in L^1$, and $q$ is bounded since $F,u$ are bounded.
Hence $r=r_u\in L^1$. As in Step~3 of Theorem~\ref{thm:stationary-range},
$F-f(a)$ and $h$ vanish a.e. on $\{u=a\}$ for each $a\in\R$.
Since $F_n-f(a)$ and $k_n$ converge locally in $L^1$ to these factors
and, along a subsequence, the signs converge a.e. off the level set,
\eqref{eq:stationary-entropy-graph} passes to the limit,
completing the proof of \eqref{eq:graph-bv}.
\end{proof}

\begin{corollary}\label{cor:contact}
Let $u\in\mathcal X_{\bar v}\cap L^\infty\cap BV$ and $h\in L^1$
satisfy \eqref{eq:entropy-graph-domain}. Then
\eqref{eq:stationary-entropy-graph} is equivalent to
\eqref{eq:contact-jump} and \eqref{eq:contact-cantor}.
In particular, if $u$ is locally absolutely continuous, then
$(u,h)\in\mathcal B_\alpha$.
\end{corollary}

\begin{proof}
The inclusions $\mathcal E_\alpha\subset\mathcal C_\alpha\subset
\mathcal B_\alpha$ and \eqref{eq:graph-bv} give the equivalence.
For locally absolutely continuous states both conditions are vacuous.
\end{proof}

\begin{lemma}\label{lem:orbit}
Suppose $U\in C([0,T];\mathcal X_{\bar v})$ with
$U-\bar v\in C^1((0,T];L^1)$. If $(U(t),h_U(t))\in\mathcal B_\alpha$
and $U'(t)+h_U(t)\ge0$ in $L^1$ for $0<t\le T$, then
\[
 S_{b-a}^\alpha U(a)\le U(b)\qquad(0\le a<b\le T).
\]
For $U'+h_U\le0$ the inequality is reversed, with equality if $U'+h_U=0$.
\end{lemma}

\begin{proof}
For $a>0$ let $m_{U'}$ denote the $L^1$ modulus of continuity of $U'$
on $[a,b]$. Put $\Delta t=(b-a)/n$, $t_i=a+i\Delta t$,
$U_i=U(t_i)$ and $V_i=(J_{\Delta t}^\alpha)^iU(a)$.
Since $U'+h_U\ge0$,
$U_{i-1}-U_i-\Delta t\,h_U(t_i)$ differs from
$-\Delta t(U'+h_U)(t_i)\le0$ by at most
$\Delta t\,m_{U'}(\Delta t)$ in $L^1$.
Comparing $V_i$ with $U_i=J_{\Delta t}^\alpha(U_i+\Delta t\,h_U(t_i))$
in \eqref{eq:limiting-resolvent-contraction} yields
\[
 \|(V_i-U_i)_+\|_1\le\|(V_{i-1}-U_{i-1})_+\|_1+\Delta t\,m_{U'}(\Delta t).
\]
Summing and applying \eqref{eq:CL-formula} proves the claim.
The negative part yields the reverse comparison. For $a\downarrow0$,
\[
 \|S_{b-a}^\alpha U(a)-S_b^\alpha U(0)\|_1
 \le\|U(a)-S_a^\alpha U(0)\|_1\to0. \qedhere
\]
\end{proof}

\begin{corollary}\label{cor:tail-profile}
Let $U$ be Lipschitz and equal to $v_-$ and $v_+$ on the left
and right tails, respectively. If $r_\alpha(U_x)\in W^{1,1}(\R)$,
then $h_U=\partial_x(f(U)+r_\alpha(U_x))\in L^1(\R)$ and
$(U,h_U)\in\mathcal B_\alpha$.
\end{corollary}

\begin{proof}
The tails give $U\in\mathcal X_{\bar v}\cap BV$ and
$f'(U)U_x\in L^1$. Apply Corollary~\ref{cor:contact}.
\end{proof}

\begin{remark}\label{rem:nonbv}
The inclusion $\mathcal E_\alpha\subset\mathcal B_\alpha$ can be strict.
Take $f=\bar v=0$ and
$0\ne\phi\in C_c^\infty(0,1)$. For $n\ge1$ let
$b_n(x)=n^{-1}\phi(n^{1/4}(x-2n))$. The supports are disjoint,
$\|b_n\|_1=O(n^{-5/4})$ and
$\|\partial_xr_\alpha(b_n')\|_1=O(n^{-3/2})$.
The finite sums yield graph pairs by Corollary~\ref{cor:tail-profile}.
Their limit belongs to $\mathcal B_\alpha$ by closedness, although
$\sum_n\TV(b_n)=\TV(\phi)\sum_n n^{-1}=\infty$.
\end{remark}

A BV orbit need not lie in the graph domain. For $f(z)=cz$, $c\ne0$,
smooth nondecreasing profiles with constant tails translate at speed $c$
by Corollary~\ref{cor:tail-profile} and Lemma~\ref{lem:orbit}.
Approximating $\mathbf1_{\{x>0\}}$ and using contraction gives
$S_t^\alpha\mathbf1_{\{x>0\}}=\mathbf1_{\{x>ct\}}$.
Here $r_u=0$ and $\partial_x f(u)=c\delta_{ct}\notin L^1$, so
\eqref{eq:entropy-graph-domain} fails.

Say $g_1-g_2$ has at most one crossing from above if for some
$c\in[-\infty,\infty]$ it is nonnegative a.e.\ to the left of $c$
and nonpositive a.e.\ to the right. Equality intervals are allowed.

\begin{proposition}\label{prop:crossing}
Suppose $g_1,g_2$ satisfy \eqref{eq:data} with the same $f$, each
in its own affine space. If $g_1-g_2$ has at most one crossing from
above, the same holds for $Jg_1-Jg_2$ with
$J=J_\lambda^{\nu,\Lambda},J_\lambda^\alpha$ or $S_t^\alpha$.
All three maps commute with translations.
\end{proposition}

\begin{proof}
Let $U_i=J_\lambda^{\nu,\Lambda}g_i$, $\Delta U=U_1-U_2$, $\Delta g=g_1-g_2$
and $A=A_{\alpha,\nu,\Lambda}$. By Theorem~\ref{thm:stationary-range}
each $U_i$ is $C^1$ with the end states of $g_i$.
For $F_i=f(U_i)-A(U_i')$, we have $F_i'=(g_i-U_i)/\lambda\in L^1$
and $F_i(\pm\infty)=f(g_i(\pm\infty))$ by taking limits along
sequences with $U_i'\to0$. Thus $F=F_1-F_2$ satisfies
$\lambda F'=\Delta g-\Delta U$ and $F=A(U_2')-A(U_1')$ at finite zeros of $\Delta U$.

Suppose $\Delta U(x)<0<\Delta U(y)$ for $x<y$ and choose
$z\in(x,y)$ with $\Delta U(z)=0$.
If $z\le c$, the component $(a,b)$ of $\{\Delta U<0\}$ containing $x$
lies to the left of $z$. There $F'>0$ a.e., yet $F(a)\ge0\ge F(b)$
by monotonicity of $A$, since $(\Delta U)'(a)\le0\le(\Delta U)'(b)$
at finite endpoints. If $a=-\infty$ then
$\Delta U(a)=\Delta g(a)\ge0$, so $\Delta U(a)=F(a)=0$.
If $z>c$, the component $(a,b)$ of $\{\Delta U>0\}$ containing $y$
has $F'<0$ a.e. but $F(a)\le0\le F(b)$, with $F(b)=0$ if
$b=\infty$ since $\Delta U(b)=\Delta g(b)\le0$. Both cases are impossible.
Thus the supremum of $\{\Delta U>0\}$ separates the signs, with
$\sup\varnothing=-\infty$.

Under local $L^1$ convergence the property persists by extracting
separating points converging in $[-\infty,\infty]$ and testing on
compact intervals on either side of the limit. Thus it passes to
$J_\lambda^\alpha$ by Theorem~\ref{thm:stationary-range}, then by
iteration and \eqref{eq:CL-formula} to the semigroup in each space.
Commutation with translations follows by uniqueness and passage to the limit,
since translates of $\bar v$ differ from it by compactly supported functions.
\end{proof}

\section{Parabolic approximation and identification of the flux}\label{sec:closure}

We identify the limiting flux by proving strong
convergence of negative slopes and excluding
cancellation with positive variation.

\subsection{Comparison and existence for fixed parameters}
Assume \eqref{eq:data}. For $\alpha,\nu,\Lambda>0$ write
$A=A_{\alpha,\nu,\Lambda}$ and consider
\begin{equation}\label{eq:approxR}
 v_t+\partial_x f(v)=\partial_x A(v_x),\qquad v(0)=v_0 .
\end{equation}
The relative energy class consists of bounded
$v\in C([0,T];\mathcal X_{\bar v})$ with
$v-\bar v\in L^\infty(0,T;L^2)$ and $v_x\in L^2(\mathcal Q_T)$.

\begin{lemma}\label{lem:smooth}
Two distributional solutions $u,v$ in this class with the same parameters
and possibly different initial data satisfy
\begin{equation}\label{eq:kato-smooth}
 \|(u(t)-v(t))_\pm\|_1\le\|(u(0)-v(0))_\pm\|_1 .
\end{equation}
If $w\in\mathcal X_{\bar v}\cap L^\infty$, $w_x\in L^2$ and
$b_w=\partial_x\{f(w)-A(w_x)\}\in L^1\cap L^2$, then
\begin{equation}\label{eq:forced-kato}
 \frac d{dt}\|w-v(t)\|_1
 \le\int_\R\sgn(w-v(t))b_w\,dx\quad\text{in }\mathcal D'(0,T).
\end{equation}
\end{lemma}

\begin{proof}
Set $z=w-v$, $\Delta f=f(w)-f(v)$ and $\Delta A=A(w_x)-A(v_x)$.
Then $z_t=\partial_x(\Delta A-\Delta f)+b_w$,
$|\Delta f|\le\operatorname{Lip}(f;I)|z|$ on an interval $I$ containing
both ranges, and $z_x\Delta A\ge\nu|z_x|^2$.
Since $z\in C([0,T];L^1)\cap L^2(0,T;H^1)$ and
$\Delta A,\Delta f\in L^2(\mathcal Q_T)$,
Lemma~\ref{lem:time-chain} with $\beta=\beta_\varepsilon^a$ yields
\[
 \frac d{dt}\int\beta(z)-\int\beta'(z)b_w
 =\int\beta''(z)z_x(\Delta f-\Delta A)
 \le\frac{\operatorname{Lip}(f;I)^2}{4\nu}\int\beta''(z)z^2 .
\]
By \eqref{eq:beta}, $\beta''(z)z^2\to0$ with dominator $C|z|$.
Dominated convergence proves \eqref{eq:forced-kato}. For $z=u-v$ we
omit the source and use $\beta_\varepsilon^\pm$. Time continuity
extends \eqref{eq:kato-smooth} to every $t\in[0,T]$.
\end{proof}

\begin{lemma}\label{lem:exhaustion}
For fixed $\alpha,\nu,\Lambda,T>0$, \eqref{eq:approxR} has a unique
distributional solution $v^{\alpha,\nu,\Lambda}$ in the relative
energy class.
\end{lemma}

\begin{proof}
\emph{Step 1. }
On $(-n,n)$ we prescribe the boundary values $v_\pm$ and use
\[
 A^\delta(p)=\nu p+\alpha^2\int_0^p(\omega_\delta*b_\Lambda)(r)\,dr,
 \qquad b_\Lambda(p)=\min\{p_-,\Lambda\}.
\]
Take $n\ge2$ so large that $\operatorname{supp}\bar v_x\subset(1-n,n-1)$.
Keep $v_0$ on $(1-n,n-1)$, extend by the corresponding end states
and convolve with $\omega_{1/n}$. These data equal $v_\pm$ within
$1-1/n$ of $\pm n$ and beyond. They stay in $I_{v_0}$ and converge
strictly in BV and in affine $L^1$ and $L^2$ by Section~\ref{subsec:data}.
Extend $f$ off this range with bounded first and
second derivatives. Compatibility and $\nu\le(A^\delta)'\le\nu+\alpha^2\Lambda$
ensure classical solvability \cite[Ch.~V]{LSU}. The maximum principle
keeps the solutions in $I_{v_0}$.

Write $w=v-\bar v$ and $b^\delta=\partial_x\{f(\bar v)-A^\delta(\bar v_x)\}$.
The $b^\delta$ are uniformly bounded in $L^1$ with common compact support.
Testing the difference from $\bar v$ by $(\beta_\varepsilon^a)'(w)$
as in Step~2 of Lemma~\ref{lem:stationary-apriori} yields
$\|w(t)\|_1\le\|w(0)\|_1+t\|b^\delta\|_1$ in the limit.
Testing by $w$ bounds $\sup_t\|w(t)\|_2^2+\nu\iint|v_x|^2$
uniformly in $n,\delta$.

For $\operatorname{supp}\bar v_x\subset(-R,R)$ we repeat the first test
with the factor $1-\chi_R$ to remove $b^\delta$.
There are no boundary terms. The transport error is $O(R^{-1})$ by
the $L^1$ bound, and the diffusion error is $O(R^{-1/2})$ by the energy
bound and $\|\chi_R'\|_2=R^{-1/2}\|\chi'\|_2$. Extending by the end
states and writing $v_0$ for the approximating datum, we obtain
\begin{equation}\label{eq:fixed-parabolic-tail}
 \sup_{0\le t\le T}\int_{|x|>2R}|v(t)-\bar v|\,dx
 \le \int_{|x|>R}|v_0-\bar v|\,dx
       +C_{T,\alpha,\nu,\Lambda}(R^{-1}+R^{-1/2}).
\end{equation}

\emph{Step 2.}
For fixed $\delta$, the equation bounds $\partial_t v_n$ in
$L^2(0,T;H^{-1}(I))$ on each bounded interval $I$ for large $n$.
By \cite[Corollary~4]{Simon}, a diagonal subsequence converges
in $L^2((0,T)\times I)$. Testing the equation for $z=v_n-v_m$ by
$\theta^2z$ with $\theta\in C_c^\infty(I)$ and using strong monotonicity,
we find
\[
 \sup_t\|\theta z(t)\|_2^2+\nu\iint\theta^2|z_x|^2
 \le C\left(\|\theta z(0)\|_2^2+\iint(\theta^2+|\theta'|^2)|z|^2\right).
\]
Thus $v_n\to v^\delta$ in $C([0,T];L^2_{\rm loc})$ with trace $v_0$,
and $v_{n,x}\to v_x^\delta$ in $L^2$ on each smaller cylinder.
The Lipschitz continuity of $A^\delta$ identifies the flux on the line.

\emph{Step 3.}
The energy bound and the equation imply $v^\delta-\bar v\in L^2(0,T;H^1)$
and $v_t^\delta\in L^2(0,T;H^{-1})$, since
$f(v^\delta)-f(\bar v)$ and $A^\delta(v_x^\delta)$ are square integrable.
Hence $v^\delta-\bar v\in C([0,T];L^2)$
\cite[Ch.~I, Proposition~2.1 and Theorem~3.1]{LionsMagenes}.
We test the difference equation by $z=v^\delta-v^{\delta'}$.
Since $|A^\delta(p)-A^{\delta'}(p)|\le\alpha^2(\delta+\delta')|p|$,
strong monotonicity and Young's inequality give
$\frac d{dt}\|z\|_2^2+\nu\|z_x\|_2^2\le C(\|z\|_2^2+
(\delta+\delta')^2\|v_x^{\delta'}\|_2^2)$.
Gr\"{o}nwall's inequality then shows that $z\to0$ in
$C([0,T];L^2)\cap L^2(0,T;H^1)$.
Consequently $A^\delta(v_x^\delta)\to A(v_x)$ in $L^2$.
The tail estimate \eqref{eq:fixed-parabolic-tail} survives both
limits by Fatou's lemma and turns local $L^2$ continuity into affine
$L^1$ continuity up to zero. Uniqueness follows from \eqref{eq:kato-smooth}.
\end{proof}

The solution remains in $I_{v_0}$ by construction.
Uniqueness and translation invariance, together with \eqref{eq:kato-smooth},
implies TVD and preservation of monotonicity.

\begin{lemma}\label{lem:truncenergy}
Given $\alpha_0,\nu_0,T>0$, there are $c,C_T>0$ such that for
$0<\alpha\le\alpha_0$, $0<\nu\le\nu_0$ and $\Lambda>0$,
$v=v^{\alpha,\nu,\Lambda}$ satisfies
\begin{equation}\label{eq:truncenergy}
 \sup_{0\le t\le T}\|v(t)-\bar v\|_2^2
 +c\alpha^2\iint_{\mathcal Q_T}\Psi_\Lambda(v_x)
 +\nu\iint_{\mathcal Q_T}|v_x|^2
 \le C_T,
\end{equation}
\begin{equation}\label{eq:bounded-slope-flux-bounds}
 \alpha^2\iint_{\mathcal Q_T}\Gamma_\Lambda(v_x)\le C_T\alpha,
 \qquad
 \|\alpha^2\Gamma_\Lambda(v_x)\|_{L^{3/2}(\mathcal Q_T)}^{3/2}
 \le C_T\alpha.
\end{equation}
\end{lemma}

\begin{proof}
We test \eqref{eq:approxR} by $w=v-\bar v$. At a.e.\ time,
$v_x\in L^1$ by TVD, so the transport estimate in Step~3 of
Lemma~\ref{lem:stationary-apriori} applies with the same end states.
Young's inequality on $\nu\int\bar v_xv_x$ and
\eqref{eq:Gamma-Psi-absorb} with $b=\bar v_x$ yield
\begin{equation}\label{eq:short-energy}
 \tfrac12\|w(t)\|_2^2+
 c\int_0^t\!\!\int_\R(\nu|v_x|^2+\alpha^2\Psi_\Lambda(v_x))
 \le\tfrac12\|w(0)\|_2^2+Ct,\qquad 0<t\le T .
\end{equation}
Rescaling gives \eqref{eq:truncenergy}.
For \eqref{eq:bounded-slope-flux-bounds}, we integrate the two inequalities
in \eqref{eq:Gamma-Psi-root}. In the first, Cauchy--Schwarz and
\eqref{eq:mass-bv} bound $\iint\Gamma_\Lambda(v_x)$ by
$(T\mu_-\iint\Psi_\Lambda(v_x)/2)^{1/2}$. Both claims now follow from
\eqref{eq:truncenergy}.
\end{proof}

The following lemma establishes additional regularity
of the spatial derivative at fixed approximation parameters,
justifying the subsequent slope estimates.

\begin{lemma}\label{lem:fixed-reg}
Let $p=v_x$ for $v=v^{\alpha,\nu,\Lambda}$. For $0<a<T$,
\[
 p\in C([a,T];L^2)\cap L^2(a,T;H^1),\qquad p_t\in L^2(a,T;H^{-1}).
\]
Moreover, $v_t,p^2\in L^2(\mathcal Q_{a,T})$ and
$\int_a^T\|p(t)\|_\infty^2\,dt<\infty$.
If $v_{0,x}\in L^2$, these conclusions hold with $a=0$ and $p(0)=v_{0,x}$.
\end{lemma}

\begin{proof}
For $h\ne0$ the quotient $D_hv=(v(\cdot+h)-v)/h$ satisfies
\[
 \partial_tD_hv=\partial_x(a_h\partial_xD_hv-b_hD_hv),
 \qquad \nu\le a_h\le\nu+\alpha^2\Lambda .
\]
Here $a_h,b_h$ are secant slopes of $A,f$ (derivatives at equal arguments),
so $|b_h|\le\operatorname{Lip}(f;I_{v_0})$.
We test by $D_hv$ times a time cutoff vanishing near zero and equal
to one on $[a,T]$. Young's inequality and $\|D_hv(t)\|_2\le\|p(t)\|_2$ yield
\[
 \operatorname*{ess\,sup}_{a<t<T}\|D_hv(t)\|_2^2+
 \nu\int_a^T\|\partial_xD_hv\|_2^2\,dt
 \le C_{a,\nu,f,I_{v_0}}\int_0^T\|p(t)\|_2^2\,dt .
\]
If $v_{0,x}\in L^2$, omitting the cutoff adds only an initial term
controlled by $\|v_{0,x}\|_2^2$. Passing to the limit as $h\to0$
gives $p\in L^2(a,T;H^1)$, so $v_t=A'(p)p_x-f'(v)p\in L^2$
and $p_t=\partial_x v_t\in L^2(a,T;H^{-1})$.
The $L^2$ continuity follows from \cite[Ch.~I, Theorem~3.1]{LionsMagenes},
and $D_xv(t)=p(t)\,dx$ extends to every $t\in[a,T]$ by duality.
Finally $H^1(\R)\subset L^\infty(\R)$ and
$\|p(t)^2\|_2\le\|p(t)\|_\infty\|p(t)\|_2$ give the remaining claims.
\end{proof}

\subsection{Convergence of the states}
\begin{proposition}\label{prop:path}
Assume \eqref{eq:data} and fix $\alpha>0$. For every $T>0$,
as $\nu\to0^+$ and $\Lambda\to\infty$ independently,
\[
 \sup_{0\le t\le T}\|v^{\alpha,\nu,\Lambda}(t)-S^\alpha_tv_0\|_1\to0 .
\]
\end{proposition}

\begin{proof}
At fixed parameters, \eqref{eq:limiting-resolvent-identity} and
\eqref{eq:fixed-contraction} make $J_\lambda=J_\lambda^{\nu,\Lambda}$
the resolvent of an $m$-$T$-accretive graph $\mathcal B^{\nu,\Lambda}$.
Its domain contains $\mathcal D_0$, since for $g\in\mathcal D_0$ the
function $b_g$ in Lemma~\ref{lem:smooth} is Lipschitz with compact
support and $J_\lambda(g+\lambda b_g)=g$ by Theorem~\ref{thm:stationary-range}.

Let $v=v^{\alpha,\nu,\Lambda}$, $\Delta t=T/N$, $u^0=v_0$ and $u^k=J_{\Delta t}u^{k-1}$.
By Theorem~\ref{thm:stationary-range}, for $k\ge1$ these bounded BV
iterates have the prescribed end states, $u_x^k\in L^2$ and
$b_{u^k}=(u^{k-1}-u^k)/(\Delta t)\in L^1\cap L^2$.
Hence \eqref{eq:forced-kato} gives for $e_k(t)=\|u^k-v(t)\|_1$
\[
 \Delta t e_k'\le\int\sgn(u^k-v)(u^{k-1}-u^k)\,dx\le e_{k-1}-e_k
 \quad\text{in }\mathcal D'(0,T).
\]
For $g\in\mathcal D_0$ put $\varepsilon_0=\|v_0-g\|_1$ and $C_g=\|b_g\|_1$.
By \eqref{eq:forced-kato} with $g$ and contraction against
$J_{\Delta t}(g+\Delta t\, b_g)$,
$\|g-v(t)\|_1\le\varepsilon_0+tC_g$ and
$\|u^k-g\|_1\le\|u^{k-1}-g\|_1+\Delta t C_g\le\varepsilon_0+k\Delta t\, C_g$.

Following Kobayashi \cite{Koba}, set $R_k(t)=\sqrt{(t-k\Delta t)^2+k(\Delta t)^2}$
and $W_k=2\varepsilon_0+C_gR_k$. For $k\ge1$,
$R_{k-1}^2-R_k^2=2\Delta t(t-k\Delta t)$, whence
\[
 \Delta t R_k'-(R_{k-1}-R_k)=\frac{(R_{k-1}-R_k)^2}{2R_k}\ge0 .
\]
Thus $\Delta t W_k'\ge W_{k-1}-W_k$, $e_0\le W_0$ and $e_k(0)\le W_k(0)$.
If $e_{k-1}\le W_{k-1}$, then $e^{t/(\Delta t)}(e_k-W_k)$ is continuous
with nonpositive distributional derivative. Induction gives
$e_k\le W_k$, hence $\|(J_{\Delta t})^Nv_0-v(T)\|_1\le2\varepsilon_0+C_g\sqrt{T\Delta t}$.
Letting $N\to\infty$ by Crandall--Liggett \cite{CrandallLiggett}
and then $g\to v_0$ identifies $v$ for arbitrary $T$ as the orbit
generated by $-\mathcal B^{\nu,\Lambda}$.

After subtracting $\bar v$, both graphs are $m$-accretive with
dense domains in $L^1(\R)$. Resolvent convergence for every input
and $\lambda>0$ (Theorem~\ref{thm:stationary-range}) gives uniform
convergence on $[0,T]$ by Br\'ezis--Pazy
\cite[Theorem~3.1]{BrezisPazySemigroup}.
\end{proof}

\subsection{Strong convergence of the negative slopes and identification of the flux}

Let $v^\alpha(t)=S_t^\alpha v_0$. By Proposition~\ref{prop:path} and the
bounds for the approximations, $v^\alpha(t)$ takes values in $I_{v_0}$
and $\TV(v^\alpha(t))\le V_0$ for every $t\ge0$.
For a regularizing sequence set $v_j=v^{\alpha,\nu_j,\Lambda_j}$,
$p_j=\partial_xv_j$ and $q_j=(p_j)_-$. We use
\begin{equation}\label{eq:compression-vars}
 \begin{gathered}
 s_j=\min\{q_j,\Lambda_j\},\quad
 \Gamma_j=\Gamma_{\Lambda_j}(p_j)=q_js_j-s_j^2/2,\quad
 \mathcal R_j=\alpha^2\Gamma_j,\\
 E_j=\int\Gamma_j,\qquad \mathcal I_j=\int s_j|\partial_xs_j|^2,
 \qquad Y_j=\|s_j\|_\infty .
 \end{gathered}
\end{equation}

\begin{lemma}\label{lem:compression-caccioppoli}
The energy $E_j$ is locally absolutely continuous on $(0,T)$ and satisfies a.e.
\begin{equation}\label{eq:H-energy-raw}
 E_j'+\nu_j\|\partial_xs_j\|_2^2+\alpha^2\mathcal I_j
 =\tfrac12\int f''(v_j)q_js_j^2\,dx .
\end{equation}
At such times $\int q_j\le\mu_-$, $E_j\le\mu_-Y_j$ and
$Y_j^4\le\mu_-\mathcal I_j$. For $0<\tau<T$,
\begin{equation}\label{eq:compression-caccioppoli}
 \operatorname*{ess\,sup}_{\tau<t<T} E_j(t)
 +\iint_{\mathcal Q_{\tau,T}}(\nu_j+\alpha^2s_j)|\partial_xs_j|^2
 \le C_{\tau,T,\alpha}
\end{equation}
uniformly in $j$. Consequently $(s_j)$ is bounded in
$L^\infty(\tau,T;L^2(\R))$ and $\zeta_j:=s_j^{3/2}$ is bounded in
$L^2(\tau,T;H^1(\R))$.
\end{lemma}

\begin{proof}
We suppress $j$ and apply Lemmas~\ref{lem:fixed-reg} and
\ref{lem:time-chain} to $\Gamma_\Lambda(p)$ away from $t=0$.
Here $\Gamma_\Lambda'(p)=-s$ and $p_x=0$ a.e.\ on the exceptional
levels $0,-\Lambda$, so $p_xs_x=-|s_x|^2$ and $qs_x=ss_x$ a.e.
In the last step below we integrate by parts using
$f'(v)s^2\in W^{1,1}(\R)$ a.e.\ in time, since $ss_x\in L^1$
and $|p|s^2=qs^2\le2\Psi_\Lambda(p)$. Thus
\[
 \begin{aligned}
 E'&=\langle p_t,-s\rangle
    =\int\{A'(p)p_x-f'(v)p\}s_x\,dx\\
   &=-\int(\nu+\alpha^2s)|s_x|^2\,dx+\int f'(v)s s_x\,dx\\
   &=-\nu\|s_x\|_2^2-\alpha^2\mathcal I
                +\tfrac12\int f''(v)qs^2\,dx .
 \end{aligned}
\]

The bound $s\le\Lambda$, local square integrability in time of
$\|p_x\|_2$ and \eqref{eq:truncenergy} give local absolute continuity
and \eqref{eq:H-energy-raw}.

The mass bound \eqref{eq:mass-bv} gives $\int q\le\mu_-$, hence $E\le\mu_-Y$.
Because $s\in H^1(\R)$ vanishes at both infinities, Cauchy--Schwarz yields
$2Y^2\le\TV(s^2)\le2\sqrt{\mu_-\mathcal I}$.
By \eqref{eq:truncenergy} there exists $t_j^*\in(\tau/2,\tau)$ such that
$\int\Psi_{\Lambda_j}(p_j(t_j^*))\le C_T/(\alpha^2\tau)$ and, by
\eqref{eq:Gamma-Psi-root},
$E_j(t_j^*)\le(\mu_-\int\Psi_{\Lambda_j}(p_j(t_j^*))/2)^{1/2}$.
Integrating \eqref{eq:H-energy-raw} from $t_j^*$ and bounding the
source by $K_f(I_{v_0})\int\Psi_{\Lambda_j}(p_j)$ gives
\eqref{eq:compression-caccioppoli} by \eqref{eq:truncenergy}.
Finally $\Gamma_j\ge s_j^2/2$, $\Psi_{\Lambda_j}(p_j)\ge s_j^3/2$ and
$|\partial_xs_j^{3/2}|^2=\tfrac94s_j|\partial_xs_j|^2$ give the
remaining bounds.
\end{proof}

\begin{lemma}\label{lem:compression-compactness}
There is a nonnegative function $q$ such that, for every $T>0$,
\begin{equation}\label{eq:q-strong-2}
 \begin{gathered}
 s_j\to q\ \text{in }L^3(\mathcal Q_T),\qquad
 q_j\to q\ \text{in }L^2(\mathcal Q_T),\\
 \Gamma_j\to q^2/2\ \text{in }L^1(\mathcal Q_T)\cap L^{3/2}(\mathcal Q_T).
 \end{gathered}
\end{equation}
\end{lemma}

\begin{proof}
Put $\delta_j=q_j-s_j$ and $e_j=(p_j)_+$. Then $p_j=e_j-s_j-\delta_j$
and $e_j\zeta_j=0$. On $\{q_j>\Lambda_j\}$ the identity $q_j=\Lambda_j+\delta_j$
implies $2\Psi_{\Lambda_j}(p_j)-s_j^3-\Lambda_j \delta_j^2=3\Lambda_j^2\delta_j+\Lambda_j \delta_j^2$.
This and \eqref{eq:truncenergy} imply
\[
 \iint_{\mathcal Q_T}(s_j^3+\Lambda_j \delta_j^2)
 \le 2\iint_{\mathcal Q_T}\Psi_{\Lambda_j}(p_j)\le C_{T,\alpha}.
\]

The first inequality below follows from $(a+b)^{3/2}\ge a^{3/2}+b^{3/2}$
for $a,b\ge0$. For the second, we expand $p_j,p_k$ as above and discard
the nonpositive terms $-e_j\zeta_k-e_k\zeta_j-\delta_j\zeta_j-\delta_k\zeta_k$.
\[
 \begin{aligned}
 |s_j-s_k|^{5/2}
 &\le(s_j-s_k)(\zeta_j-\zeta_k)\\
 &\le-(p_j-p_k)(\zeta_j-\zeta_k)+\delta_j\zeta_k+\delta_k\zeta_j .
 \end{aligned}
\]

Fix $0<\tau<T$. In this paragraph norms without a time argument
are over $\mathcal Q_{\tau,T}$. Spatial integration by parts gives
\[
 \|s_j-s_k\|_{5/2}^{5/2}
 \le \|v_j-v_k\|_2\|\partial_x(\zeta_j-\zeta_k)\|_2
    +\|\delta_j\|_2\|\zeta_k\|_2+\|\delta_k\|_2\|\zeta_j\|_2 .
\]
Here $v_j-v_k,\zeta_j-\zeta_k\in L^2(\tau,T;H^1(\R))$.
The right side vanishes in the limit by Proposition~\ref{prop:path},
the common range bound, Lemma~\ref{lem:compression-caccioppoli}
and $\delta_j\to0$ in $L^2(\mathcal Q_T)$. Also,
\[
 \iint_{\mathcal Q_{\tau,T}}s_j^6
 \le\operatorname*{ess\,sup}_{\tau<t<T}\|s_j(t)\|_2^2
      \int_\tau^T Y_j^4\,dt\le C_{\tau,T,\alpha}
\]
by $Y_j^4\le\mu_-\mathcal I_j$ and \eqref{eq:compression-caccioppoli}.
Interpolation gives strong $L^3$ convergence to $q$ on each strip,
consistently on overlaps. Since $\|s_j\delta_j\|_{3/2}\le\|s_j\|_6\|\delta_j\|_2\to0$,
$\Gamma_j=s_j^2/2+s_j\delta_j\to q^2/2$ in $L^{3/2}$ there.

By Proposition~\ref{prop:path}, $(v_j)$ is equicontinuous in affine $L^1$,
hence in affine $L^2$ by the common range bound. Each $v_j$ starts at $v_0$.
Thus the two endpoint energies in \eqref{eq:short-energy} differ by
$o(1)$ uniformly in $j$, giving
\[
 \lim_{\tau\to0^+}\sup_j\int_0^\tau\!\!\int_\R
          \Psi_{\Lambda_j}(p_j)\,dx\,dt=0 .
\]
Since $s_j^3\le2\Psi_{\Lambda_j}(p_j)$, this and \eqref{eq:Gamma-Psi-root}
make $s_j,\Gamma_j$ Cauchy in $L^3,L^{3/2}$ on $\mathcal Q_T$,
respectively. Interpolation with $\iint_{\mathcal Q_T}s_j\le T\mu_-$ gives
$L^2$ convergence of $s_j$. The two remaining convergences follow from $q_j=s_j+\delta_j$ and
$2\Gamma_j=q_j^2-\delta_j^2$.
\end{proof}

\begin{lemma}\label{lem:branch-complementarity}
For each $t>0$ write $D_xv^\alpha(t)=p^\alpha(t)\,dx+D_x^sv^\alpha(t)$
as in \eqref{eq:BV-notation}. For $q$ in
Lemma~\ref{lem:compression-compactness}, the Jordan decomposition
for a.e.\ $t>0$ is
\begin{equation}\label{eq:branch-jordan}
 D_xv^\alpha(t)=\mu_t^+-q(t)\,dx,\qquad
 \mu_t^+\ge0,\quad \mu_t^+\perp q(t)\,dx .
\end{equation}
Thus $\mu_t^+=(D_xv^\alpha(t))^+$ and $q=(p^\alpha)_-$ a.e.
\end{lemma}

\begin{proof}
Affine $L^1$ continuity and TVD give weak-* continuity of
$t\mapsto D_xv^\alpha(t)$ by density of smooth tests in $C_0(\R)$.
We choose $p^\alpha$ as the finite limit of $\omega_{1/n}*D_xv^\alpha(t)$
where it exists and zero elsewhere. This jointly Borel function gives
the density at each time by differentiation of measures.

On $\mathcal Q_{\tau,T}$, $\zeta_j=s_j^{3/2}\to \zeta=q^{3/2}$ strongly in $L^2$
by \eqref{eq:q-strong-2}. Lemma~\ref{lem:compression-caccioppoli}
gives $\zeta\in L^2(\tau,T;H^1(\R))$ by weak compactness. For $g_j=\zeta_j-\zeta$,
\[
 \int_\tau^T\|g_j(t)\|_\infty^2\,dt
 \le 2\|g_j\|_{L^2(\mathcal Q_{\tau,T})}
        \|\partial_xg_j\|_{L^2(\mathcal Q_{\tau,T})}\to0 .
\]
Thus along a subsequence, for a.e.\ $t$,
$\zeta_j(t)\to \zeta(t)$ in $C_0(\R)$ and $q_j(t)\to q(t)$ in $L^2(\R)$.
Fix such a time with $D_xv_j(t)=p_j(t)\,dx$, $e_j(t)=(p_j(t))_+$
and $e_j(t)\zeta_j(t)=0$ a.e.\ for all $j$.
Applying \eqref{eq:mass-bv} and exhausting $\R$
yields $\int_\R q(t)\le\mu_-$.
Since $v_j(t)\to v^\alpha(t)$ in affine $L^1$,
\[
 e_j(t)\,dx=D_xv_j(t)+q_j(t)\,dx
 \stackrel{*}{\rightharpoonup}
 \mu_t^+:=D_xv^\alpha(t)+q(t)\,dx .
\]
The bound $\int e_j(t)\le V_0$ extends convergence from smooth
compactly supported tests to $C_0(\R)$. Thus $\mu_t^+\ge0$ and
$\int \zeta(t)\,d\mu_t^+=\lim_j\int(\zeta(t)-\zeta_j(t))e_j(t)\,dx=0$.
Hence $\zeta(t)=0$ $\mu_t^+$-a.e., while $q(t)=\zeta(t)^{2/3}$ Lebesgue-a.e.
This gives \eqref{eq:branch-jordan} by countable exhaustion in time.
\end{proof}

\begin{theorem}\label{thm:general-constitutive-closure}
Assume \eqref{eq:data} and fix $\alpha>0$.

\emph{(i)} The orbit $v^\alpha$ stays in $I_{v_0}$ and
$\TV(v^\alpha(t))\le V_0$. For every $t>0$,
\begin{equation}\label{eq:general-exact-law}
 (D_xv^\alpha(t))^-=q^\alpha(t)\,dx,\qquad
 q^\alpha(t):=(p^\alpha(t))_-\in L^2(\R).
\end{equation}
Set $\mathcal R^\alpha(t)=r_\alpha(p^\alpha(t))=\alpha^2q^\alpha(t)^2/2$.
Its spatial integral is lower semicontinuous on $(0,\infty)$.

\emph{(ii)} For every regularizing sequence and $T>0$,
\eqref{eq:q-strong-2} holds with $q=q^\alpha$.
The full diffusion flux $A_{\alpha,\nu_j,\Lambda_j}(p_j)$ converges to
$-\mathcal R^\alpha$ in $L^1(\mathcal Q_T)\cap L^{3/2}(\mathcal Q_T)$. Moreover,
\begin{gather}
 v_t^\alpha+\partial_x f(v^\alpha)+\partial_x\mathcal R^\alpha=0
 \quad\text{in }\mathcal D',\label{eq:weakpair}\\
 \|\mathcal R^\alpha\|_{L^1(\mathcal Q_T)}\le K_T\alpha,
 \qquad
 \|\mathcal R^\alpha\|_{L^{3/2}(\mathcal Q_T)}^{3/2}\le K_T\alpha ,
 \label{eq:selected-flux-L1}
\end{gather}
where $K_T$ can be chosen uniformly for $0<\alpha\le\alpha_0$
at any fixed $\alpha_0>0$.

\emph{(iii)} For every convex $\eta\in C^2$ and $k\in\R$,
\begin{gather}
 \partial_t\eta(v^\alpha)+\partial_xQ_\eta(v^\alpha)
 \le-\partial_x\{\eta'(v^\alpha)\mathcal R^\alpha\},\label{eq:entropyweak}\\
 \partial_t|v^\alpha-k|
 +\partial_x\!\left[\sgn(v^\alpha-k)\{f(v^\alpha)-f(k)\}\right]
 \le -\partial_x\{\sgn(v^\alpha-k)\mathcal R^\alpha\}
 \label{eq:kruzkov-relaxed}
\end{gather}
in $\mathcal D'((0,\infty)\times\R)$.
\end{theorem}

\begin{proof}
The range and variation bounds precede \eqref{eq:compression-vars}.
By Lemmas~\ref{lem:compression-compactness} and~\ref{lem:branch-complementarity},
$q=(p^\alpha)_-$ a.e.\ and $\mathcal R_j\to\mathcal R^\alpha$ strongly
in both spaces in (ii). Thus $E_j\to\|q^\alpha\|_2^2/2$ in $L^1(0,T)$.
Now \eqref{eq:compression-caccioppoli} bounds $\|q^\alpha(t)\|_2$ a.e.\
on each positive-time strip. For arbitrary $t>0$, choose $t_n\to t$
in such a strip where the bound and \eqref{eq:branch-jordan} hold.
Along a subsequence $q^\alpha(t_n)\rightharpoonup g$ in $L^2$.
Passing to the limit in $-D_xv^\alpha(t_n)\le q^\alpha(t_n)\,dx$
by continuity of the states gives $-D_xv^\alpha(t)\le g\,dx$.
Since $g\ge0$, the negative variation is absolutely continuous
with density $0\le q^\alpha(t)\le g$. This proves
\eqref{eq:general-exact-law} at every positive time.
For arbitrary $t_n\to t>0$ pass to a subsequence realizing the
$\liminf$ of the norms, assumed finite. Repeating the argument and
using weak lower semicontinuity gives
$\|q^\alpha(t)\|_2\le\|g\|_2\le\liminf_n\|q^\alpha(t_n)\|_2$.

TVD and \eqref{eq:truncenergy} yield
$\|\nu_jp_j\|_{L^1(\mathcal Q_T)}\le T\,V_0\,\nu_j$ and
$\|\nu_jp_j\|_{L^2(\mathcal Q_T)}^2\le C_T\nu_j$.
Interpolation proves the asserted convergence of $\nu_jp_j-\mathcal R_j$.
We can therefore pass to the limit in \eqref{eq:approxR}
and \eqref{eq:bounded-slope-flux-bounds} to obtain
\eqref{eq:weakpair} and \eqref{eq:selected-flux-L1}.

For convex $\eta$, Lemma~\ref{lem:time-chain} applied locally yields
\[
 \partial_t\eta(v_j)+\partial_xQ_\eta(v_j)
 =\partial_x\{\eta'(v_j)(\nu_jp_j-\mathcal R_j)\}
 -\nu_j\eta''(v_j)p_j^2+\eta''(v_j)p_j\mathcal R_j .
\]
The last two terms are nonpositive since $p_j\mathcal R_j\le0$.
Along a subsequence, $\eta'(v_j)$ converges a.e.\ to $\eta'(v^\alpha)$
and is uniformly bounded. Strong flux convergence in $L^1$ and
dominated convergence against $\mathcal R^\alpha$ prove
\eqref{eq:entropyweak}. Taking $\eta(r)=\beta_\varepsilon^a(r-k)$
and letting $\varepsilon\downarrow0$ yields \eqref{eq:kruzkov-relaxed}
with $\sgn(0)=0$.
\end{proof}

\begin{remark}\label{rem:truncation-essential}
Truncation is essential for $L^3$ convergence. For $f=0$ and a decreasing
step of height $\Omega>0$ at zero, $q_j=-v_{j,x}\ge0$ has mass $\Omega$
and trace $\Omega\delta_0$ by monotonicity and affine continuity.
It satisfies $q_{j,t}=\partial_{xx}\Phi_j(q_j)$ with
$0\le\Phi_j(q)=\nu_jq+\alpha^2\Gamma_{\Lambda_j}(-q)\le L_jq$
for $q\ge0$, where $L_j=\nu_j+\alpha^2\Lambda_j$.
Testing by $x^2\chi_R$ and using Fatou's lemma and dominated convergence
on the uniformly bounded second derivatives gives
$\int x^2q_j\le2L_j\Omega t$ a.e.
At least half the mass lies in $|x|\le2\sqrt{L_jt}$, so H\"older's
inequality yields $\int q_j^3\ge\Omega^3/(128L_jt)$, which is not
integrable at zero.
\end{remark}

\begin{remark}\label{rem:nonconvex-expansion-atom}
For $f(r)=-r^2/2$ and $a>0$, let
$v_0=-a\mathbf1_{(-\infty,0)}+a\mathbf1_{(0,\infty)}$.
This step is a stationary Lax shock since $f'(-a)>0>f'(a)$.
The increasing viscous layer $V_\nu(x)=a\tanh(ax/(2\nu))$ satisfies
$\nu V_\nu'=(a^2-V_\nu^2)/2$ and is stationary for every $\Lambda$.
Since $\|V_\nu-v_0\|_1=4\nu\log 2$, contraction gives
$\|v^{\alpha,\nu,\Lambda}(t)-v_0\|_1\le8\nu\log 2$.
Proposition~\ref{prop:path} now yields $D_xv^\alpha(t)=2a\delta_0$
for every $t>0$. Thus $\mu_t^+$ in \eqref{eq:branch-jordan} may be
singular for nonconvex fluxes.
\end{remark}

\section{Sharp slope bounds and comparison}\label{sec:intrinsic}

\subsection{One-sided slope bounds}

For $I=[m,M]$ of length $\Omega=M-m>0$, let
$w_{I,0}=m+\Omega\mathbf1_{\{x<0\}}$ and $w_I(t)=S_t^\alpha w_{I,0}$.
We bound negative slopes and prove step extremality for every $C^2$ flux.
Uniform convexity also controls positive slopes.

The following comparison principle on the real line
will be used to establish the one-sided slope bounds.

\begin{lemma}\label{lem:whole-line-comparison}
Let $Z\in C([0,T];L^2_{\rm loc})\cap L^2(0,T;H^1_{\rm loc})$
with $Z_t\in L^2(0,T;H^{-1}_{\rm loc})$ satisfy
\[
 Z_t+\beta_0 Z_x-\partial_x(aZ_x)=S,\qquad
 S\le c(t)Z\quad\text{a.e. on }\{Z>0\}.
\]
Assume $0\le c\in L^1(0,T)$, $\beta_0$ bounded, $0<a_0\le a\le a_1<\infty$
for constants $a_0,a_1$, and $S\in L^2((0,T)\times K)$ for each compact
interval $K$. If $Z(0)\le0$ and $Z_+\in L^2(\mathcal Q_T)$, then
$Z(t)\le0$ a.e.\ in space for every $t\in[0,T]$.
\end{lemma}

\begin{proof}
Only $Z_+$ needs to be globally square integrable.
We apply Lemma~\ref{lem:time-chain} locally with $\eta(r)=(r_+)^2/2$
and test with $\chi_R^2$ (cf.\ \cite[Ch.~III, \S7]{LSU}).
Young's inequality bounds the drift and cutoff terms by
\[
 \left|\int(\beta_0\chi_R^2+2a\chi_R\chi_R')Z_+\partial_x Z_+\right|
 \le \tfrac{a_0}2\int\chi_R^2|\partial_x Z_+|^2+
 C\int(\chi_R^2+|\chi_R'|^2)Z_+^2 .
\]
Since $SZ_+\le c Z_+^2$, integration from zero using local $L^2$ continuity yields
\[
 \|\chi_R Z_+(t)\|_2^2\le
 \int_0^t(C+2c(s))\|\chi_R Z_+(s)\|_2^2\,ds+
 \frac{C}{R^2}\iint_{\mathcal Q_T} Z_+^2 .
\]
Gronwall's inequality and $R\to\infty$ prove the claim.
\end{proof}

\begin{assumption}\label{ass:convex}
There is $\kappa>0$ such that $f''\ge\kappa$ on $I_{v_0}$.
\end{assumption}

\begin{lemma}\label{lem:oleinik}
Under Assumption~\ref{ass:convex}, for all $\alpha,\nu,\Lambda>0$
both $v=v^{\alpha,\nu,\Lambda}$ and $v=v^\alpha$ satisfy
$D_xv(t)\le(\kappa t)^{-1}dx$ for every $t>0$.
\end{lemma}

\begin{proof}
The data $v_{0,\varepsilon}=\omega_\varepsilon*v_0$ take values in $I_{v_0}$,
with $\|v_{0,\varepsilon}-v_0\|_1\le\varepsilon V_0$ and
$v_{0,\varepsilon}'\in L^2\cap L^\infty$. For the corresponding
fixed-parameter solution $v_\varepsilon$, Lemma~\ref{lem:fixed-reg}
applies from time zero. With $p=\partial_x v_\varepsilon$,
$a=A_{\alpha,\nu,\Lambda}'(p)$ and $b=f'(v_\varepsilon)$, we have
\[
 p_t+bp_x-\partial_x(a p_x)=-f''(v_\varepsilon)p^2 .
\]
Choose $\delta>0$ with $\delta^{-1}\ge\|(v_{0,\varepsilon}')_+\|_\infty$
and put $B_\delta(t)=(\kappa t+\delta)^{-1}$. For $Z=p-B_\delta$,
the source $-f''(v_\varepsilon)p^2+\kappa B_\delta^2$ is nonpositive on
$\{Z>0\}$. Since $Z_+\le|p|$, Lemma~\ref{lem:whole-line-comparison}
implies $p\le B_\delta\le(\kappa t)^{-1}$ for $t>0$.
At each $t>0$ we pass to the limit in distributions
first as $\varepsilon\downarrow0$ by Lemma~\ref{lem:smooth},
then along the regularizing sequence by Proposition~\ref{prop:path}.
\end{proof}

To bound the negative variation, we return to general $f\in C^2$ and
write $I=I_{v_0}=[m,M]$ with $m<M$.
The following elementary properties of concave and
convex envelopes will be used to construct the
comparison bounds for negative slopes.

\begin{lemma}\label{lem:envelope}
For Lipschitz $g$ on $I$, its least concave majorant is
\[
 \operatorname{cav}_I g(z)=\inf_{k\in\mathbb Q}
 \left\{kz+\max_{y\in I}(g(y)-ky)\right\}.
\]
It agrees with $g$ at the endpoints and with the chord of $g$ on each
component of $\{\operatorname{cav}_I g>g\}$. The map is nonexpansive in
the uniform norm. The dual statements hold for the greatest convex minorant
$\operatorname{vex}_I g=-\operatorname{cav}_I(-g)$.
\end{lemma}

\begin{proof}
The infimum over real slopes is a concave majorant. Supporting lines
of any concave majorant bound it from above in the interior, and
the Lipschitz bound supplies lines through the endpoint values.
Continuity in $k$ permits rational slopes, and the formula implies
nonexpansiveness. Where the gap is positive, replacing the majorant
on a sufficiently short neighborhood by its chord preserves concavity
and still majorizes $g$. Minimality forces local affinity, hence
affinity on the component, whose endpoints are contact points.
\end{proof}

For $d\ge0$ set
\begin{equation}\label{eq:majorant}
 g_d(z)=f(z)+dz^2/2,\qquad H_d=\operatorname{cav}_I g_d-g_d,\qquad H_*=\max_I H_0 .
\end{equation}
For a second comparison we use the integrated Barenblatt profile
\begin{equation}\label{eq:barenblatt}
 \xi_0=(9/2)^{1/3},\qquad G(\xi)=\tfrac16(\xi_0^2-\xi^2)_+,
 \qquad W(\xi)=\int_\xi^\infty G(r)\,dr .
\end{equation}
Since $\int G=1$, $W:[-\xi_0,\xi_0]\to[0,1]$ has a continuous inverse.
For $J=[l,l+A]$, $A>0$, define
\[
 b_J(t,z)=\frac{A}{(A\alpha^2t)^{1/3}}\,
   G\left(W^{-1}\left(\frac{z-l}{A}\right)\right),\qquad
 B_J(t,z)=\tfrac{\alpha^2}2 b_J(t,z)^2 .
\]
For $t>0$, $b_J(t,z)$ is the slope magnitude at height $z\in J$
of the step solution for $f=0$, as proved in Proposition~\ref{prop:pure}
later. It vanishes at both endpoints.

\begin{theorem}\label{thm:inverse-oleinik}
Assume \eqref{eq:data}, $\alpha>0$ and $\Omega>0$. Fix $t>0$ and write
$v=v^\alpha(t)$. The pointwise bounds below hold a.e.\ in $x$.

\emph{(a) General data.} The density $q^\alpha(t)$ in \eqref{eq:general-exact-law} satisfies
\begin{align}
 \tfrac{\alpha^2}2(q^\alpha(t))^2
 &\le H_d(v)+\frac{\alpha^2}{2d^2t^2}\qquad(d>0),
 \label{eq:tilted}\\
 \tfrac{\alpha^2}2(q^\alpha(t))^2
 &\le H_0(v)+B_I(t,v).
 \label{eq:barrier}
\end{align}
In particular, with $c_0=\xi_0^2/6$,
\begin{equation}\label{eq:inverse-oleinik-optimized}
 \alpha\|q^\alpha(t)\|_\infty\le
 \left(2H_*+c_0^2\Omega^{4/3}(\alpha/t)^{2/3}\right)^{1/2}.
\end{equation}

\emph{(b) Decreasing step.} For $v_0=w_{I,0}$,
\begin{equation}\label{eq:step-lower}
 H_0(v)\le\tfrac{\alpha^2}2(q^\alpha(t))^2 .
\end{equation}
Moreover, $(\operatorname{vex}_I f-f)(v)\le\mathcal R^\alpha(t)-B_I(t,v)\le H_0(v)$.
The maximal slope magnitude $Q_I(t)=\|q^\alpha(t)\|_\infty$ of this step satisfies
\begin{equation}\label{eq:inverse-oleinik-sharp-longtime}
 \lim_{t\to0^+}\frac{(\alpha^2t)^{1/3}}{\Omega^{2/3}}
        Q_I(t)=c_0,\qquad
 \lim_{t\to\infty}\alpha Q_I(t)=\sqrt{2H_*}.
\end{equation}
The error in the first limit is $O(t^{2/3})$ for fixed $f,\alpha,I$.
Both asymptotic constants in \eqref{eq:inverse-oleinik-optimized}
are sharp over all data satisfying \eqref{eq:data} with values in $I$
and arbitrary end states in $I$.
\end{theorem}

\begin{proof}
We compare the negative of the slope, $\sigma$, with a barrier $\phi$
depending on time and the state. Step~1 reduces the comparison to
Lemma~\ref{lem:whole-line-comparison}. Steps~2 and~3 give upper bounds,
Step~4 proves reverse bounds for the step, and Step~5 establishes sharpness.

\emph{Step 1. }
Let $v_\varepsilon$ solve \eqref{eq:approxR} for fixed $\alpha,\nu,\Lambda$
with datum $v_{0,\varepsilon}$ as in Lemma~\ref{lem:oleinik}.
Its values lie in the original interval $I$. Write
\[
 \sigma=-\partial_x v_\varepsilon,\quad a(\sigma)=\nu+\alpha^2\min(\sigma_+,\Lambda),
 \quad P_\nu(r)=\nu r+\alpha^2r^2/2,\quad b=f'(v_\varepsilon).
\]
Lemma~\ref{lem:fixed-reg} ensures $\sigma^2\in L^2(\mathcal Q_T)$,
$\int_0^T\|\sigma(t)\|_\infty^2\,dt<\infty$ and
\[
 \sigma_t+b\sigma_x-\partial_x(a\sigma_x)=f''(v_\varepsilon)\sigma^2,
 \qquad \partial_t v_\varepsilon+b\partial_x v_\varepsilon=-a\sigma_x .
\]
For $\phi\in C^{1,2}([0,T]\times I)$ set $Z=\sigma-\phi(t,v_\varepsilon)$,
evaluating all partial derivatives of $\phi$ at $(t,v_\varepsilon)$.
We take $a'=\alpha^2\mathbf1_{\{0<\sigma<\Lambda\}}$ since $\sigma_x=0$
a.e.\ on the levels $0,\Lambda$. With $Z_x=\sigma_x+\sigma\phi_z$,
the terms in $a\phi_z\sigma_x$ cancel. Substituting $\sigma_x=Z_x-\sigma\phi_z$ in $-a'\sigma\phi_z\sigma_x$ yields
\begin{equation}\label{eq:P-evolution}
 Z_t+(b+a'\sigma\phi_z)Z_x-\partial_x(aZ_x)
 =\{f''(v_\varepsilon)+a\phi_{zz}+a'\phi_z^2\}\sigma^2-\phi_t .
\end{equation}
The drift is bounded since $|a'\sigma|\le\alpha^2\Lambda$.

Suppose $0<\phi<\Lambda$ and $Z(0)\le0$. On $\{Z>0\}$,
$0\le a(\sigma)-P_\nu'(\phi)\le\alpha^2 Z$ even for $\sigma\ge\Lambda$.
Since $a'\le\alpha^2$, the source in \eqref{eq:P-evolution} is at most
\begin{equation}\label{eq:barrier-residual}
 \{f''(v_\varepsilon)+(P_\nu(\phi))_{zz}\}\sigma^2-\phi_t+
 \alpha^2\|\phi_{zz}\|_\infty\|\sigma(t)\|_\infty^2 Z .
\end{equation}
If the sum of the first two terms is nonpositive,
Lemma~\ref{lem:whole-line-comparison} implies $Z\le0$ because $Z_+\le|\sigma|$
and the coefficient of $Z$ is integrable in time.

For fixed $\varepsilon$ and auxiliary parameters we let $\nu\downarrow0$,
$\Lambda\to\infty$ with $\Lambda>\max\phi$.
Proposition~\ref{prop:path} yields $S_t^\alpha v_{0,\varepsilon}$,
whose $L^1$ distance from $v^\alpha(t)$ is at most $\varepsilon V_0$.
At fixed $t>0$ we test against nonnegative $C_c^\infty$ functions.
Local $L^1$ convergence of the states and uniform convergence of the
continuous bounds on $I$ suffice to pass to the limit.
A nonnegative upper bound for $-D_xv^\alpha(t)$ bounds its positive part
$q^\alpha(t)\,dx$ as well.

\emph{Step 2.}
Fix $d>0$ and an affine $\mathfrak a\ge g_d$ on $I$.
With $y(t)=(y_0^{-1}+dt)^{-1}$ and $y_0>\|(v_{0,\varepsilon}')_-\|_\infty$,
define $\phi>0$ by $P_\nu(\phi)=\mathfrak a-g_d+P_\nu(y)$.
Then $\phi\ge y$ ensures the initial comparison, and on $\{Z>0\}$
the first two terms of \eqref{eq:barrier-residual} sum to
\[
 -d\sigma^2+d y^2\frac{\nu+\alpha^2y}{\nu+\alpha^2\phi}\le0 .
\]
Since $\alpha^2(\phi^2-y^2)/2\le\mathfrak a-g_d$ and $y\le1/(dt)$,
Step~1 yields \eqref{eq:tilted} with $\mathfrak a-g_d$ in place of $H_d$.
By Lemma~\ref{lem:envelope} we can take the infimum over rational slopes
for rational $d>0$ outside a common null set. Nonexpansiveness then
extends the bound to every $d>0$.

\emph{Step 3. }
We enlarge $I$ to $J=[m-\eta,M+\eta]$, $\eta>0$, so that $b_J(s,z)>0$
on $I$ for $s>0$. With $A=|J|$ and $\ell=(A\alpha^2s)^{1/3}$, the
change of variable $z=m-\eta+A W(\xi)$ gives $\xi_z=-1/(AG(\xi))$.
Since $G'=-\xi/3$ there,
\[
 \partial_z B_J=\frac{\alpha^2 A\xi}{3\ell^2},\qquad
 \partial_{zz} B_J=-\frac1{3s b_J},\qquad
 \partial_s B_J=-\frac{\alpha^2 b_J^2}{3s}.
\]
Choose $\tau>0$ small enough that
$\min_I b_J(\tau,\cdot)\ge\|(v_{0,\varepsilon}')_-\|_\infty$.
For affine $\mathfrak a\ge f$ set $s=t+\tau$, $C_\tau=\max_I b_J(\tau,\cdot)$
and define $\phi>0$ by
\[
 P_\nu(\phi)=\mathfrak a-f+B_J(s,z)+\nu C_\tau .
\]
Since $b_J\le C_\tau$, we have $\phi\ge b_J$. On $\{Z>0\}$
the first two terms in \eqref{eq:barrier-residual} sum to
\[
 -\frac{\sigma^2}{3s b_J}
 +\frac{\alpha^2 b_J^2}{3s(\nu+\alpha^2\phi)}
 \le-\frac{\sigma^2-b_J^2}{3s b_J}\le0.
\]
At fixed $t,\tau>0$, $\phi\to\alpha^{-1}\sqrt{2(\mathfrak a-f+B_J)}$
uniformly on $I$ as $\nu\downarrow0$. After Step~1's regularization limit
we let $\tau\downarrow0$, then $\varepsilon\downarrow0$, and apply
Lemma~\ref{lem:envelope}. Finally $b_J(t,\cdot)\to b_I(t,\cdot)$
uniformly on $I$ as $\eta\downarrow0$ by uniform continuity of $W^{-1}$.
This proves \eqref{eq:barrier}, and $\max G=c_0$ implies
\eqref{eq:inverse-oleinik-optimized}.

\emph{Step 4.}
We prove $\sigma\ge\phi_+(t,v_\varepsilon)$ for $v_0=w_{I,0}$ using two choices of $\Phi$,
\[
 \Phi(t,z)=H_0(z)\quad\text{or}\quad
 \Phi(t,z)=B_I(t+\tau,z)+\mathfrak a(z)-f(z),
\]
where $\tau>0$ and $\mathfrak a\le f$ is affine on $I$. Comparison with
translates ensures $\sigma\ge0$ and $w_I(t)$ nonincreasing.
Both choices satisfy $\Phi(t,z)\le\Phi(0,z)$ and $\Phi\le0$ at the endpoints.
On $\{H_0>0\}$ we have $H_0''=-f''$ by Lemma~\ref{lem:envelope}.
For $B_I$ the identities of Step~3 hold on $(m,M)$.

To avoid differentiating at contact points, fix $\delta>0$ and extend
the nonnegative inverse of $P_\nu$ smoothly to negative arguments.
For $a_0=\min\{\delta/2,\nu^2/(4\alpha^2)\}$, take a smooth
$0\le\theta\le1$ equal to zero below $-a_0$ and one above $-a_0/2$. Put
\[
 R_\nu(y)=\frac{\sqrt{\nu^2+2\alpha^2\int_0^y\theta(s)\,ds}-\nu}{\alpha^2},
 \qquad \phi=R_\nu(\Phi-\delta).
\]
The radicand is at least $\nu^2/2$. Since $\phi$ is constant where
$\Phi\le\delta/2$, it belongs to $C^{1,2}([0,T]\times I)$.
The set $K=\{\Phi(0,\cdot)\ge\delta\}$ is a compact subset of $(m,M)$.
We have $\phi_+\le C=\sqrt{2\max_I \Phi(0,\cdot)_+}/\alpha$ and
$\phi_+=0$ off $K$. We may assume $K\ne\varnothing$.

Take $\Lambda>C$. Since $\omega>0$ on $(-1,1)$, the condition
$v_{0,\varepsilon}(x)\in K$ confines $x/\varepsilon$ to a compact
subinterval of $(-1,1)$. There
$-v_{0,\varepsilon}'=\Omega\omega_\varepsilon\ge c_K/\varepsilon$.
Thus $-Z(0)\le0$ for all small $\varepsilon$, uniformly in $\nu$.
Also $(-Z)_+\le C\,|v_\varepsilon-v_0|/\operatorname{dist}(K,\{m,M\})$
is square integrable because $v_\varepsilon-\bar v\in L^\infty(0,T;L^2)$
and $\bar v-v_0$ has compact support.

On $\{-Z>0\}$ we have $0\le\sigma<\phi<\Lambda$ and $P_\nu(\phi)=\Phi-\delta$.
By \eqref{eq:P-evolution} the source for $-Z$ is
\[
 \alpha^2\phi_{zz}\sigma^2(-Z)+
 \frac{\Phi_t}{\nu+\alpha^2\phi}-(f''+\Phi_{zz})\sigma^2 .
\]
At $\sigma=0$ this reduces to $\phi_t$. The last two terms vanish for
$\Phi=H_0$. Otherwise, writing $s=t+\tau$ and $b_I=b_I(s,v_\varepsilon)>0$,
we have $P_\nu(\phi)\le\alpha^2 b_I^2/2$ and hence $\phi\le b_I$.
As $(\nu+\alpha^2\phi)\sigma^2\le(2P_\nu(\phi)-\nu\phi)\phi\le\alpha^2 b_I^3$,
their sum satisfies
\[
 -\frac{\alpha^2 b_I^2}{3s(\nu+\alpha^2\phi)}+\frac{\sigma^2}{3s b_I}\le0 .
\]
The source is therefore at most $\alpha^2 C^2\|\phi_{zz}\|_\infty(-Z)$.
Lemma~\ref{lem:whole-line-comparison} proves the desired comparison at every time.

Since $0\le \alpha^{-1}\sqrt{2(\Phi-\delta)_+}-\phi_+\le\nu/\alpha^2$,
we pass to the limit as in Step~1, first removing the regularization
and then letting $\varepsilon\downarrow0$. By monotonicity and
\eqref{eq:general-exact-law}, $-D_xw_I(t)=q^\alpha(t)\,dx$.
In both cases we let $\delta\downarrow0$. The first gives \eqref{eq:step-lower}.
In the second, letting $\tau\downarrow0$ at fixed $t>0$ and applying
Lemma~\ref{lem:envelope} to $-f$ yields
$\mathcal R^\alpha(t)\ge B_I(t,v)+(\operatorname{vex}_I f-f)(v)$.

\emph{Step 5.}
By \eqref{eq:barrier} and \eqref{eq:step-lower},
\[
 0\le\mathcal R^\alpha(t)-H_0(w_I(t))
 \le c_0^2\Omega^{4/3}(\alpha/t)^{2/3}/2 .
\]
The step orbit is Lipschitz by
\eqref{eq:inverse-oleinik-optimized},
and its range contains $(m,M)$. Hence
$\|H_0(w_I(t))\|_\infty=H_*$,
proving the long-time limit.
 For short times we use the same range
property at $z_c=(m+M)/2$, where $B_I(t,\cdot)$ is maximal.
With $\ell=(\Omega\alpha^2t)^{1/3}$ and $\theta_t=\ell^2/(\alpha^2\Omega^2)$,
Step~4 and \eqref{eq:inverse-oleinik-optimized} yield
\[
 c_0^2-2(f-\operatorname{vex}_I f)(z_c)\theta_t\le(\ell Q_I(t)/\Omega)^2
 \le c_0^2+2H_*\theta_t .
\]
The error estimate follows since $c_0>0$. For smaller ranges $J\subseteq I$,
$\operatorname{cav}_J f\le\operatorname{cav}_I f$ on $J$ and $|J|\le|I|$
ensure the same bound \eqref{eq:inverse-oleinik-optimized}.
Constant data are covered by the maximum principle.
\end{proof}

\begin{corollary}\label{cor:slope-curvature}
Under the hypotheses of Theorem~\ref{thm:inverse-oleinik}, the
following bounds hold a.e.\ in space for each $t>0$.

\emph{(a)} If $f''\le-\kappa_-<0$ on $I$, then
\begin{equation}\label{eq:concave-slope}
 q^\alpha(t)\le1/(\kappa_-t).
\end{equation}
\emph{(b)} Under Assumption~\ref{ass:convex}, put $\pi_I(z)=(z-m)(M-z)/2$ and
\[
 s_*=\frac{f(M)-f(m)}{M-m},\qquad G_*(z)=f(m)+s_*(z-m)-f(z).
\]
Then $\kappa\pi_I\le G_*\le K_f(I)\pi_I$ and
\begin{equation}\label{eq:inverse-oleinik-pointwise}
 \tfrac{\alpha^2}2(q^\alpha(t))^2
 \le\gamma G_*(v^\alpha(t))
    +\frac{\alpha^2}{2(\gamma-1)^2\kappa^2t^2},\qquad \gamma>1 .
\end{equation}
\end{corollary}

\begin{proof}
In (a), $g_{\kappa_-}$ is concave, so $H_{\kappa_-}=0$ in \eqref{eq:tilted}.
In (b), the chord of $g_d$ gives $H_d=G_*+d\pi_I$.
The bounds on $G_*$ follow by comparing second derivatives and endpoint values.
We take $d=(\gamma-1)\kappa$ in \eqref{eq:tilted}.
\end{proof}

\begin{example}[Traveling wave]\label{ex:traveling-wave}
Under Assumption~\ref{ass:convex}, $G_*\ge\kappa\pi_I$ makes
$X(z)=\alpha\int_z^M (2G_*(r))^{-1/2}\,dr$ finite up to $m$.
Its inverse $V$ satisfies $-\alpha V'=\sqrt{2G_*(V)}$ and
$V''=G_*'(V)/\alpha^2$ in the transition. Extend $V$ by $M$ on the left
and $m$ on the right. Then $V\in C^{1,1}$ and
$f(V)+r_\alpha(V')=s_*V+f(m)-s_*m$.
Since $V'$ is compactly supported, the translates $V(\cdot-s_*t)$
are $C^1$ in affine $L^1$. Corollary~\ref{cor:tail-profile} and
Lemma~\ref{lem:orbit} give $S_t^\alpha V=V(\cdot-s_*t)$.
This wave attains $\alpha\|V'\|_\infty=\sqrt{2H_*}$ at all times.

For Burgers flux $f(z)=z^2/2$, $G_*=\pi_I$ and $s_*=c=(m+M)/2$.
With $\xi=x-ct$, the profile is, up to translation,
\[
 V(\xi)=
 \begin{cases}
 M,&\xi\le-\pi\alpha/2,\\
 c-\frac{\Omega}{2}\sin(\xi/\alpha),&|\xi|<\pi\alpha/2,\\
 m,&\xi\ge\pi\alpha/2 .
 \end{cases}
\]
\end{example}

\subsection{Contraction under uniform convexity}\label{subsec:convex-contraction}
\begin{lemma}\label{lem:W13}
Under Assumption~\ref{ass:convex}, $v^\alpha(t)\in W^{1,\infty}(\R)$
for every $t>0$. For $0<\tau<T$,
\[
 \sup_{\tau\le t\le T}\|v^\alpha(t)\|_{W^{1,\infty}(\R)}<\infty,\qquad
 v^\alpha-\bar v\in L^3(\tau,T;W^{1,3}(\R))
\]
and $r_\alpha(v_x^\alpha)\in L^\infty(\mathcal Q_{\tau,T})\cap
L^{3/2}(\mathcal Q_{\tau,T})$.
\end{lemma}

\begin{proof}
For nonconstant data, Lemma~\ref{lem:oleinik} and
\eqref{eq:inverse-oleinik-pointwise} with $\gamma=2$ imply
\[
 |D_xv^\alpha(t)|\le C_\tau\,dx,\qquad
 C_\tau=\left(\frac{4H_*}{\alpha^2}+\frac1{\kappa^2\tau^2}\right)^{1/2},
 \quad \tau\le t\le T .
\]
Constant data are immediate. By TVD and the Borel representative in
Lemma~\ref{lem:branch-complementarity},
$\iint_{\mathcal Q_{\tau,T}}|v_x^\alpha|^3\le C_\tau^2(T-\tau)V_0$.
For $w=v^\alpha-\bar v$, the range bound and affine continuity bound
$\|w(t)\|_3^3\le\|w(t)\|_\infty^2\|w(t)\|_1$ uniformly. Since $\bar v_x\in L^3$,
Fubini gives a strongly measurable pair $(w,w_x)$ in the closed graph
of the weak derivative on $L^3(\R)$. The flux bounds follow from
$r_\alpha(p)=\alpha^2(p_-)^2/2$.
\end{proof}

\begin{definition}\label{def:intrinsic}
Fix $\alpha,T>0$ and assume \eqref{eq:data}. Let $\kappa=\kappa(v_0)$ be as in
Assumption~\ref{ass:convex}. A function
$v\in C([0,T];\mathcal X_{\bar v})\cap L^\infty(\mathcal Q_T)$
with $v(0)=v_0$ and $\sup_{0\le t\le T}\TV(v(t))<\infty$
is a BV weak solution satisfying the Oleinik bound if there is a measurable
$q_v\ge0$ on $\mathcal Q_T$ with $q_v\in L^3(\mathcal Q_{\tau,T})$
for every $0<\tau<T$, such that for a.e. $t\in(0,T)$
\begin{equation}\label{eq:intrinsic-branch-measures}
 (D_xv(\cdot,t))^-=q_v(\cdot,t)\,dx,
 \qquad
 (D_xv(\cdot,t))^+\le (\kappa t)^{-1}\,dx,
\end{equation}
and, with $\mathcal R_v:=\frac{\alpha^2}{2}q_v^2$, the function $v$
satisfies \eqref{eq:weakpair} in $\mathcal D'(\mathcal Q_T)$
with $(v^\alpha,\mathcal R^\alpha)$ replaced by $(v,\mathcal R_v)$.
\end{definition}

\begin{proposition}\label{prop:intrinsic-regularity}
Under Assumption~\ref{ass:convex}, $v^\alpha$ belongs to the class in
Definition~\ref{def:intrinsic}. Every member $v$ of this class satisfies
$v-\bar v\in L^3(\tau,T;W^{1,3}(\R))$ and
$\mathcal R_v=r_\alpha(v_x)\in L^{3/2}(\mathcal Q_{\tau,T})$ for $0<\tau<T$.
\end{proposition}

\begin{proof}
For the orbit, the measure bounds and equation follow from
Theorem~\ref{thm:general-constitutive-closure} and Lemma~\ref{lem:oleinik}.
The required integrability follows from \eqref{eq:selected-flux-L1}, since
$\iint_{\mathcal Q_T}(q^\alpha)^3
=(2/\alpha^2)^{3/2}\iint_{\mathcal Q_T}(\mathcal R^\alpha)^{3/2}<\infty$.

For any such $v$, \eqref{eq:intrinsic-branch-measures} implies
$D_xv(t)=p_v(t)\,dx$ for a.e.\ $t$, with a jointly Borel density as
in Lemma~\ref{lem:branch-complementarity}. Since $(p_v)_-=q_v$ and
$\int(p_v)_+^3\le(\kappa\tau)^{-2}\TV(v(t))$ for a.e.\ $t>\tau$,
we have $p_v\in L^3(\mathcal Q_{\tau,T})$. The argument of
Lemma~\ref{lem:W13} now applies.
\end{proof}

\begin{remark}\label{rem:branch}
For $f(r)=r^2/2$ the stationary step $u$ from $a$ to $-a$, $a>0$,
has zero slope a.e. With $q_u=\mathcal R_u=0$, its conservative flux
is constant and it satisfies the upper Oleinik bound. The jump coefficient
in the \Kruzkov inequality is $\min\{k^2-a^2,0\}$. Yet
$D_xu=-2a\delta_0$ violates \eqref{eq:intrinsic-branch-measures}.
A condition on the density alone would admit both this step and
$S_t^\alpha u$, which is Lipschitz for $t>0$ by Lemma~\ref{lem:W13}.
\end{remark}

Uniform convexity supplies the upper slope bound used to control
the positive variation density in $L^3$ on each positive-time strip.

\begin{theorem}\label{thm:intrinsicuniq}
Let $u,w$ satisfy Definition~\ref{def:intrinsic} in the same affine
space for common $\alpha,T,f$ and data $u_0,w_0$, allowing different
convexity constants on their initial ranges. Then, for $0\le s<t\le T$,
\begin{align}
 \|(u(t)-w(t))_+\|_1&\le\|(u(s)-w(s))_+\|_1,\label{eq:positivecontract}\\
 \|u(t)-w(t)\|_1&\le\|u(s)-w(s)\|_1.\label{eq:intrinsiccontract}
\end{align}
In particular $S_t^\alpha v_0$ is the unique solution in this class
from $v_0$. It satisfies \eqref{eq:entropyweak} and
\eqref{eq:kruzkov-relaxed} with flux $\mathcal R_v$.
\end{theorem}

\begin{proof}
Fix $0<\tau<T$ and write
\[
 z=u-w,\qquad \Delta f=f(u)-f(w),\qquad
 \Delta r=r_\alpha(w_x)-r_\alpha(u_x).
\]
Then $z_t=\partial_x(\Delta r-\Delta f)$ and $z_x\Delta r\ge0$ by
monotonicity of $r_\alpha$. Proposition~\ref{prop:intrinsic-regularity}
yields $z\in L^3(\tau,T;W^{1,3}(\R))$ and
$\Delta r\in L^{3/2}(\mathcal Q_{\tau,T})$.
On a compact interval $J$ containing both ranges,
$|\Delta f|\le\max_J|f'|\,|z|$, so $\Delta f$ also belongs to $L^{3/2}$
by boundedness and $L^1$ continuity of $z$.

With $\beta=\beta_\varepsilon^+$, the local chain rule of
Lemma~\ref{lem:time-chain} pairs $z_x$ with $\Delta r-\Delta f$.
The sign of the diffusive term gives
\[
 \begin{aligned}
 \partial_t\beta(z)+\partial_x\{\beta'(z)(\Delta f-\Delta r)\}
  &=\beta''(z)z_x(\Delta f-\Delta r)\\
  &\le \max_J|f'|\,|z_x|\,|z|\beta''(z).
 \end{aligned}
\]
By \eqref{eq:beta} and local integrability of $z_x$, the upper bound
vanishes in $L^1_{\rm loc}$. Dominated convergence on the left yields
\[
 \partial_t z_+ + \partial_x\{\mathbf1_{\{z>0\}}(\Delta f-\Delta r)\}\le0.
\]
Testing with $\psi(t)\chi_R(x)$ for $0\le\psi\in C_c^\infty(\tau,T)$,
we use $\|\chi_R'\|_\infty=O(R^{-1})$ for the transport term and
$\|\chi_R'\|_3=O(R^{-2/3})$ for diffusion. Both boundary terms vanish
since $\Delta f\in L^1$ and $\Delta r\in L^{3/2}$ on this strip.
As $R\to\infty$ we obtain $\int_\tau^T\|z(t)_+\|_1\psi'(t)\,dt\ge0$.
Since $\tau>0$ is arbitrary, continuity extends \eqref{eq:positivecontract}
to $0$ and $T$. Interchanging $u,w$
and adding proves \eqref{eq:intrinsiccontract}. Setting $s=0$ and
$w(t)=S_t^\alpha u_0$ proves uniqueness. Both entropy inequalities
now follow from Theorem~\ref{thm:general-constitutive-closure}.
\end{proof}

\begin{remark}\label{rem:contraction-scope}
For any $f\in C^2(\R)$ both contractions still hold in the same affine
space if, in Definition~\ref{def:intrinsic}, we replace uniform convexity
and the upper slope bound by
\[
 (D_xv(t))^+=a_v(t)\,dx\ \text{for a.e. }t,\qquad
 a_v\in L^3(\mathcal Q_{\tau,T})\quad(0<\tau<T)
\]
for each solution, retaining all other requirements.
Indeed $v_x=a_v-q_v\in L^3(\mathcal Q_{\tau,T})$ suffices for the proof.
This does not establish existence. The singular positive variation
in Remark~\ref{rem:nonconvex-expansion-atom} excludes that orbit.
\end{remark}

\subsection{Extremality of the decreasing step}\label{subsec:extremal}
For general $f\in C^2(\R)$ fix $I=[m,M]$, $m<M$. For the step orbit
$w=w_I$ the slope $q=-w_x$ has initial trace $(M-m)\delta_0$ by affine
$L^1$ continuity. Differentiating the equation gives
\[
 q_t+\partial_x(f'(w)q)=\tfrac{\alpha^2}{2}\partial_{xx}(q^2),
 \qquad w(x,t)=m+\int_x^\infty q(y,t)\,dy .
\]
Since the speed can depend on the entire tail of $q$, we compare states.
Let $\mathcal A_I$
consist of all data satisfying \eqref{eq:data} with $I_{v_0}\subseteq I$ and
arbitrary end states in $I$. A rise within $[x,x+h]$ can make the net
drop $v(x,t)-v(x+h,t)$ smaller than the negative variation.

\begin{theorem}\label{thm:extremal}
Fix $\alpha>0$ and $f$. For $t,h>0$, writing $v(t)=S_t^\alpha v_0$,
we have
\[
\begin{aligned}
 \operatorname{osc}_I^-(t,h)&:=\max_x\{w_I(x,t)-w_I(x+h,t)\}\\
 &=\max_{v_0\in\mathcal A_I}\operatorname*{ess\,sup}_x
                    \{v(x,t)-v(x+h,t)\},\\
 Q_I(t)&=\lim_{h\to0^+}\operatorname{osc}_I^-(t,h)/h
       =\max_{v_0\in\mathcal A_I}\|q^\alpha(t)\|_\infty .
\end{aligned}
\]
Both maxima are nonincreasing in $t$.
\end{theorem}

\begin{proof}
Fix $t>0$, $v_0\in\mathcal A_I$ and $w=w_I(t)$. Both profiles lie in $I$
by Theorem~\ref{thm:general-constitutive-closure}. As in Step~5 of Theorem~\ref{thm:inverse-oleinik},
$w$ is nonincreasing and Lipschitz with $\|w_x\|_\infty=Q_I(t)$
and end states $M,m$ (Section~\ref{subsec:data}). Its drop over $h$ tends to
zero at both infinities and has a positive maximum since $w$ is nonincreasing and nonconstant.

Choose Lebesgue points $x<y$ of $v(t)$ and let $h=y-x$.
If $v(x,t)-v(y,t)>\operatorname{osc}_I^-(t,h)$, choose $a$ by continuity so that
\[
 v(y,t)+\operatorname{osc}_I^-(t,h)<w(x-a)<v(x,t).
\]
Then $w(y-a)\ge w(x-a)-\operatorname{osc}_I^-(t,h)>v(y,t)$. Thus
$w(\cdot-a)-v(t)$ is negative and then positive on sets of positive
measure in disjoint ordered neighborhoods of $x,y$.
This contradicts Proposition~\ref{prop:crossing} since
$w_{I,0}(\cdot-a)-v_0$ is nonnegative left of $a$ and nonpositive right of it.
For fixed $h$, $x$ and $x+h$ are Lebesgue points for a.e.\ $x$.

Since $\operatorname{osc}_I^-(t,h)\le hQ_I(t)$ and
$\liminf_{h\to0^+}\operatorname{osc}_I^-(t,h)/h\ge-w_x(x)$ at each
differentiability point, the limit is $Q_I(t)$. Also
$v(x,t)+Q_I(t)x$ is nondecreasing on the Lebesgue points, so
$-D_xv(t)\le Q_I(t)\,dx$. This bounds $q^\alpha(t)$ by
\eqref{eq:general-exact-law}.
The step attains both maxima. Restarting from
$w_I(s)\in\mathcal A_I$ proves monotonicity by the semigroup property.
\end{proof}

Since $\mathcal A_J\subseteq\mathcal A_I$ for every nondegenerate subinterval
$J\subseteq I$, Theorem~\ref{thm:extremal} implies
\begin{equation}\label{eq:subinterval-Q}
 Q_J(t)\le Q_I(t),\qquad t>0.
\end{equation}

\section{The vanishing-\texorpdfstring{$\alpha$}{alpha} limit and \texorpdfstring{$L^1$}{L1} error estimates}\label{sec:limit}

Under \eqref{eq:data}, the \Kruzkov solution $u$ of \eqref{eq:cl} from $v_0$
belongs to $C([0,T];\mathcal X_{\bar v})$, since TVD and $u_t=-D_x f(u)$ imply
$\|u(t)-u(s)\|_1\le |t-s|V_0\max_{I_{v_0}}|f'|$ \cite{Kr,Bressan}.

\begin{lemma}[Kuznetsov estimate]\label{lem:kuznetsov}
Let $z\in C([0,T];\mathcal X_{\bar v})\cap L^\infty(\mathcal Q_T)$
with $z(0)=v_0$. Suppose that for some $\mathcal G\in L^1(\mathcal Q_T)$
and every convex $\eta\in C^2$,
\[
 \partial_t\eta(z)+\partial_x Q_\eta(z)
 \le-\partial_x(\eta'(z)\mathcal G)
 \quad\text{in }\mathcal D'(\mathcal Q_T).
\]
For every $\rho>0$ and $0\le t\le T$, with a numerical constant $C$,
\begin{equation}\label{eq:kuz-functional}
 \|z(t)-u(t)\|_1\le C\left(\rho V_0+
 \rho^{-1}\|\mathcal G\|_{L^1(\mathcal Q_t)}\right).
\end{equation}
\end{lemma}

\begin{proof}
We use the doubling argument of \cite{Ku,BP}. Taking
$\eta=\beta_\varepsilon^a(\cdot-k)$, subtracting $Q_\eta(k)$ from the
flux and letting $\varepsilon\downarrow0$
gives the \Kruzkov inequalities with defect
$-\partial_x(\sgn(z-k)\mathcal G)$ by dominated convergence.
Test the inequalities for $z(x,t)$ and $u(y,s)$, each with the other
state as constant, against
$\psi(t)\omega_\delta(t-s)\omega_\rho(x-y)\chi_R(x)$,
where $0\le\psi\in C_c^\infty(0,T)$ and $\delta$ is small.
Add and integrate. The operators $\partial_t+\partial_s$ and $\partial_x+\partial_y$
annihilate the product of mollifiers. The cutoff errors vanish as $R\to\infty$, since $f$
is Lipschitz on the ranges and
$\int |z(x,t)-u(x-h,s)|\,dx\le\|z(t)-u(s)\|_1+|h|V_0$.
Bound the defect using $\|\omega_\rho'\|_1=c_\omega/\rho$ before
letting $\delta\downarrow0$. Affine $L^1$ continuity gives, in distributions,
\[
 \frac{d}{dt}\iint |z(x,t)-u(y,t)|\omega_\rho(x-y)\,dx\,dy
 \le \frac{c_\omega}{\rho}\|\mathcal G(t)\|_1 .
\]
Integrate from $0$ to $t$. The initial data agree, and TVD for $u$
bounds the two averaging errors by $2\rho V_0$ in total.
Thus \eqref{eq:kuz-functional} holds with $C=\max\{2,c_\omega\}$
for the fixed mollifier of Section~\ref{subsec:notation}.
\end{proof}

The source in \eqref{eq:H-energy-raw} is nonpositive for concave $f$.

\begin{theorem}\label{thm:limit}
Set $K_+=K_f^+(I_{v_0})$ and
$\Delta_T=\sup_{0\le t\le T}\|v^\alpha(t)-u(t)\|_1$.
For every $\alpha>0$ and $t>0$,
\begin{equation}\label{eq:mass-all}
 \frac12\|q^\alpha(t)\|_2^2
 \le \sqrt{K_+/2}\,\frac{\mu_-^2}{\alpha}
      +\left(\frac{\mu_-^5}{3\alpha^2t}\right)^{1/3}.
\end{equation}
For all $\alpha,T>0$,
\begin{equation}\label{eq:sqrt}
 \Delta_T\le C\left(K_+^{1/4}\alpha^{1/2}V_0^{3/2}T^{1/2}
                 +\alpha^{2/3}V_0^{4/3}T^{1/3}\right).
\end{equation}
If $V_0>0$ and $f''\le-\kappa_-<0$ on $I_{v_0}$, then
\[
 \Delta_T\le C\frac{\alpha V_0}{\sqrt{\kappa_-}}
        \sqrt{1+\log_+\!\left(\frac{T\kappa_-^{3/2}V_0}{\alpha}\right)} .
\]
The constants $C$ are absolute and independent of $\alpha$, $T$, $f$, and $v_0$. In particular, $v^\alpha\to u$ in
$C([0,T];\mathcal X_{\bar v})$ as $\alpha\to0^+$.
\end{theorem}

\begin{proof}
By \eqref{eq:entropyweak} we can use Lemma~\ref{lem:kuznetsov} with
$z=v^\alpha$ and $\mathcal G=\mathcal R^\alpha$. With
$P_T=\|\mathcal R^\alpha\|_{L^1(\mathcal Q_T)}$, taking the infimum over
$\rho>0$ in \eqref{eq:kuz-functional} yields $\Delta_T\le C\sqrt{V_0P_T}$, also if $V_0P_T=0$.
By Theorem~\ref{thm:general-constitutive-closure}, for every measurable
$\mathcal T\subset(0,T)$,
\begin{equation}\label{eq:mass-transfer}
 \frac12\int_{\mathcal T}\|q^\alpha(t)\|_2^2\,dt
 =\frac1{\alpha^2}\int_{\mathcal T}\!\!\int_\R\mathcal R^\alpha\,dx\,dt
 =\lim_{j\to\infty}\int_{\mathcal T} E_j(t)\,dt .
\end{equation}

If $\mu_-=0$, \eqref{eq:mass-bv} forces $E_j=0$, hence $P_T=\Delta_T=0$
and $q^\alpha(t)=0$ for $t>0$ by lower semicontinuity.
For $\mu_->0$ put $E_*=\sqrt{K_+/2}\,\mu_-^2/\alpha$.
In \eqref{eq:compression-vars} we suppress $j$. Using
$\mathcal I\ge Y^4/\mu_-$ and $\mu_-Y\ge E$ from
Lemma~\ref{lem:compression-caccioppoli}, we find on $\{E>E_*\}$ that
\[
 E'\le\tfrac12 K_+\mu_-Y^2-\alpha^2\mathcal I
 \le-\frac{\alpha^2}{\mu_-}Y^2\left(Y^2-\frac{E_*^2}{\mu_-^2}\right)
 \le-\frac{\alpha^2}{\mu_-^5}(E-E_*)^4.
\]
Thus $y=(E-E_*)_+$ is locally absolutely continuous with $y'\le-\alpha^2y^4/\mu_-^5$ a.e.
If $y(t)>0$, then $y(s)\ge y(t)$ for $0<s\le t$.
Integrating $(y^{-3})'\ge3\alpha^2/\mu_-^5$ from $a$ to $t$ and sending
$a\downarrow0$ yields the bound, valid also for $y(t)=0$,
\begin{equation}\label{eq:energy-control}
 E_j(t)\le E_*+\left(\frac{\mu_-^5}{3\alpha^2t}\right)^{1/3}.
\end{equation}
By \eqref{eq:mass-transfer} this proves \eqref{eq:mass-all} a.e., hence
everywhere by lower semicontinuity. Integrating, we obtain
$P_T\le\alpha^2 E_*T+\tfrac12 3^{2/3}\alpha^{4/3}\mu_-^{5/3}T^{2/3}$,
which proves \eqref{eq:sqrt} since $\mu_-\le V_0$.

If $f''\le-\kappa_-<0$, then \eqref{eq:concave-slope} and
\eqref{eq:mass-bv} imply $\|q^\alpha(t)\|_2^2\le\mu_-/(\kappa_-t)$.
Set $t_0=\alpha/(\kappa_-^{3/2}\mu_-)$. Integrating \eqref{eq:mass-all} with $K_+=0$
up to $\min\{t_0,T\}$ and the last bound thereafter gives
\[
 P_T\le\frac{\alpha^2\mu_-}{\kappa_-}
 \left(\tfrac12 3^{2/3}+\tfrac12\log_+(T/t_0)\right),
\]
which proves the claim since $\mu_-\le V_0$.
\end{proof}

The following pure-diffusion step solution shows that the exponent $2/3$ on $\alpha$
 in \eqref{eq:sqrt} is sharp for concave fluxes.
For $f=0$, a decreasing step attains this rate at each fixed $t>0$.

\begin{proposition}\label{prop:pure}
Let $f\equiv0$ and $I=[m,M]$ with $m<M$.
With $G,W,\xi_0$ from \eqref{eq:barenblatt} and
$\ell(t)=(\Omega\alpha^2t)^{1/3}$, we have
$w_I(t)=m+\Omega W(\cdot/\ell(t))$ for $t>0$ and, for all $t\ge0$,
\begin{equation}\label{eq:pure-step}
 \|w_I(t)-w_{I,0}\|_1=\tfrac38\xi_0 \Omega^{4/3}(\alpha^2t)^{1/3}.
\end{equation}
\end{proposition}

\begin{proof}
Since $\int G=2\xi_0^3/9=1$, the integrated Barenblatt profile
$w=m+\Omega W(x/\ell(t))$ joins $M$ to $m$ \cite[Ch.~4]{VazquezPME}.
For $|\xi|<\xi_0$, $G'=-\xi/3$ gives
$-\xi W'/3=(|W'|W')'/2$. As $G^2\in C_c^1$, the flux is continuous
across both endpoints, so $w_t+\partial_x r_\alpha(w_x)=0$ globally.
Corollary~\ref{cor:tail-profile} gives $(w(t),-w_t(t))\in\mathcal B_\alpha$.
On compact subintervals of $t>0$, $w_t$ is continuous with common
compact support, so $w-\bar v$ is $C^1$ in $L^1$. By symmetry and Fubini,
\[
 \|w(t)-w_{I,0}\|_1=2\Omega\ell(t)\int_0^{\xi_0}\xi G(\xi)\,d\xi
 =\frac{\xi_0^4}{12}\Omega\ell(t)=\tfrac38\xi_0 \Omega\ell(t).
\]
This gives the initial trace, so Lemma~\ref{lem:orbit} identifies
$w(t)=w_I(t)$ and proves \eqref{eq:pure-step}.
\end{proof}

\begin{samepage}
\section{Conclusion and open questions}\label{sec:conclusion}

We have established global well-posedness and
a quantitative convergence theory for the
compression-activated nonlinear
$\alpha$-regularization (CAN-$\alpha$) equation
\eqref{eq:model}. For each fixed $\alpha>0$,
the equation admits a unique global semigroup
evolution, with order preservation and
$L^1$-contractive dependence on initial data.

Additional results characterize the constitutive structure of the solutions
and demonstrate their positive-time regularity and comparison properties.
Finally, as $\alpha\to0^+$, the CAN-$\alpha$
solutions converge quantitatively to the
\Kruzkov{} entropy solution of the underlying
scalar conservation law \eqref{eq:cl}.

Under uniform bounds on $V_0$ and $K_f^+(I_{v_0})$, what is the optimal
uniform $L^1$ error exponent over all fluxes on bounded time intervals?
Theorem~\ref{thm:limit} and Proposition~\ref{prop:pure} place it in $[1/2,2/3]$.
For which nonconvex fluxes and data does a solution in the class of
Remark~\ref{rem:contraction-scope} exist?

\end{samepage}
\section*{Declaration of competing interest}
The authors declare that they have no known competing financial interests or
personal relationships that could have appeared to influence the work
reported in this paper.

\section*{Data availability}
All arguments are analytical. No external datasets were used.

\section*{Declaration of generative AI and AI-assisted technologies in the manuscript preparation process}
During the preparation of this work, the authors used ChatGPT
(GPT-6.3 Astra, OpenAI)  for language editing,
formatting assistance, and structural review of the manuscript. No text,
analysis, or conclusions were accepted without the authors' review.
The authors reviewed and edited all material produced with this tool
and take full responsibility for the content of the published article.

\setlength{\bibsep}{0.05\baselineskip plus 1pt minus 0.6pt}


\begin{thebibliography}{99}

\bibitem{AFP}
L. Ambrosio, N. Fusco, and D. Pallara,
\emph{Functions of Bounded Variation and Free Discontinuity Problems},
Oxford University Press, Oxford, 2000,
\doi{10.1093/oso/9780198502456.001.0001}.

\bibitem{AndreuCasellesMazon}
F. Andreu-Vaillo, V. Caselles, and J. M. Maz\'on,
\emph{Parabolic Quasilinear Equations Minimizing Linear Growth Functionals},
Progress in Mathematics, vol. 223, Birkh\"auser, Basel, 2004,
\doi{10.1007/978-3-0348-7928-6}.

\bibitem{AndrewsClutterbuck}
B. Andrews and J. Clutterbuck,
\emph{Lipschitz bounds for solutions of quasilinear parabolic
equations in one space variable},
J. Differential Equations \textbf{246} (2009), no. 11, 4268--4283,
\doi{10.1016/j.jde.2009.01.024}.

\bibitem{ACtime}
B. Andrews and J. Clutterbuck, \emph{Time-interior gradient estimates
for quasilinear parabolic equations}, Indiana Univ. Math. J.
\textbf{58} (2009), 351--380, \doi{10.1512/iumj.2009.58.3756}.

\bibitem{Angenent}
S. Angenent, \emph{The zero set of a solution of a parabolic equation},
J. Reine Angew. Math. \textbf{390} (1988), 79--96, \doi{10.1515/crll.1988.390.79}.

\bibitem{Anzellotti}
G. Anzellotti,
\emph{Pairings between measures and bounded functions and compensated
compactness},
Ann. Mat. Pura Appl. (4) \textbf{135} (1983), 293--318,
\doi{10.1007/bf01781073}.

\bibitem{BenilanCrandall}
Ph. B\'enilan and M. G. Crandall,
\emph{Completely accretive operators},
in: Semigroup Theory and Evolution Equations, Lecture Notes in Pure and
Applied Mathematics, vol. 135, Marcel Dekker, New York, 1991, pp. 41--75.

\bibitem{BenilanDiaz}
Ph. B\'enilan and J. I. D\'iaz,
\emph{Pointwise gradient estimates of solutions to onedimensional nonlinear parabolic equations},
J. Evol. Equ. \textbf{3} (2003), 577--602,
\doi{10.1007/s00028-003-0097-8}.

\bibitem{BenilanToure}
Ph. B\'enilan and H. Tour\'e,
\emph{Sur l'\'equation g\'en\'erale
$u_t=a(\cdot,u,\varphi(\cdot,u)_x)_x+v$ dans $L^1$.
II. Le probl\`eme d'\'evolution},
Ann. Inst. H. Poincar\'e C Anal. Non Lin\'eaire \textbf{12} (1995),
no. 6, \href{https://www.numdam.org/item/AIHPC_1995__12_6_727_0/}{727--761}.

\bibitem{BenilanWittbold}
Ph. B\'enilan and P. Wittbold,
\emph{On mild and weak solutions of elliptic--parabolic problems},
Adv. Differential Equations \textbf{1} (1996), no. 6, 1053--1073,
\doi{10.57262/ade/1366895244}.

\bibitem{BP}
F. Bouchut and B. Perthame,
\emph{Kru\v{z}kov's estimates for scalar conservation laws revisited},
Trans. Amer. Math. Soc. \textbf{350} (1998), 2847--2870,
\doi{10.1090/s0002-9947-98-02204-1}.

\bibitem{Bressan}
A. Bressan,
\emph{Hyperbolic Systems of Conservation Laws: The One-Dimensional Cauchy Problem},
Oxford University Press, Oxford, 2000.

\bibitem{BrezisPazySemigroup}
H. Br\'ezis and A. Pazy,
\emph{Convergence and approximation of semigroups of nonlinear operators in
Banach spaces},
J. Funct. Anal. \textbf{9} (1972), no. 1, 63--74,
\doi{10.1016/0022-1236(72)90014-6}.

\bibitem{CarrilloDegenerate}
J. Carrillo,
\emph{Entropy solutions for nonlinear degenerate problems},
Arch. Ration. Mech. Anal. \textbf{147} (1999), no. 4, 269--361,
\doi{10.1007/s002050050152}.

\bibitem{CasellesFluxLimited}
V. Caselles,
\emph{On the entropy conditions for some flux limited diffusion equations},
J. Differential Equations \textbf{250} (2011), no. 8, 3311--3348,
\doi{10.1016/j.jde.2011.01.027}.

\bibitem{ChenFrid}
G.-Q. Chen and H. Frid,
\emph{Divergence-measure fields and hyperbolic conservation laws},
Arch. Ration. Mech. Anal. \textbf{147} (1999), no. 2, 89--118,
\doi{10.1007/s002050050146}.

\bibitem{ChenPerthame}
G.-Q. Chen and B. Perthame,
\emph{Well-posedness for non-isotropic degenerate parabolic--hyperbolic equations},
Ann. Inst. H. Poincar\'e Anal. Non Lin\'eaire \textbf{20} (2003), no. 4, 645--668,
\doi{10.1016/s0294-1449(02)00014-8}.

\bibitem{Clutterbuck}
J. Clutterbuck, \emph{Parabolic equations with continuous initial data},
Ph.D. thesis, Australian National University, 2004, arXiv:math/0504455,
\doi{10.48550/arXiv.math/0504455}.

\bibitem{CrandallLiggett}
M. G. Crandall and T. M. Liggett,
\emph{Generation of semi-groups of nonlinear transformations on general
Banach spaces},
Amer. J. Math. \textbf{93} (1971), no. 2, 265--298,
\doi{10.2307/2373376}.

\bibitem{Dafermos}
C. M. Dafermos,
\emph{Hyperbolic Conservation Laws in Continuum Physics}, 4th ed.,
Grundlehren Math. Wiss., vol. 325, Springer, Berlin, 2016.

\bibitem{GilettiMatano}
T. Giletti and H. Matano,
\emph{Existence and uniqueness of propagating terraces},
Commun. Contemp. Math. \textbf{22} (2020), no. 6, 1950055,
\doi{10.1142/S021919971950055X}.

\bibitem{KimGeometric}
Y.-J. Kim,
\emph{A geometric one-sided inequality for zero-viscosity limits},
arXiv:1306.3577 (2013),
\doi{10.48550/arXiv.1306.3577}.

\bibitem{Koba}
Y. Kobayashi, \emph{Difference approximation of Cauchy problems for
quasi-dissipative operators and generation of nonlinear semigroups},
J. Math. Soc. Japan \textbf{27} (1975), 640--665,
\doi{10.2969/jmsj/02740640}.

\bibitem{Kr}
S. N. Kru\v{z}kov,
\emph{First order quasilinear equations in several independent variables},
Math. USSR-Sb. \textbf{10} (1970), 217--243,
\doi{10.1070/sm1970v010n02abeh002156}.

\bibitem{Ku}
N. N. Kuznetsov,
\emph{Accuracy of some approximate methods for computing the weak solutions of a first-order quasi-linear equation},
USSR Comput. Math. Math. Phys. \textbf{16} (1976), no. 6, 105--119,
\doi{10.1016/0041-5553(76)90046-x}.

\bibitem{LSU}
O. A. Ladyzhenskaya, V. A. Solonnikov, and N. N. Ural'tseva,
\emph{Linear and Quasi-linear Equations of Parabolic Type},
Translations of Mathematical Monographs, vol. 23,
American Mathematical Society, Providence, RI, 1968.

\bibitem{LeeChoiKimPINN}
D. Lee, Y. Choi, and B.-S. Kim,
\emph{Parameter estimation and adaptive solution of the Leray--Burgers
equation using physics-informed neural networks},
Results Appl. Math. \textbf{27} (2025), 100619,
\doi{10.1016/j.rinam.2025.100619}.

\bibitem{LionsMagenes}
J.-L. Lions and E. Magenes,
\emph{Non-Homogeneous Boundary Value Problems and Applications},
vol.~1, Grundlehren Math. Wiss., vol.~181, Springer, Berlin, 1972,
\doi{10.1007/978-3-642-65161-8}.

\bibitem{LiuSemigroup}
Y. Liu,
\emph{``Co-properties'' of the nonlinear semi-group on $L^\infty$ generated by a scalar conservation law with $p$-Laplacian viscosity},
J. Math. Phys. \textbf{66} (2025), 011502,
\doi{10.1063/5.0191287}.

\bibitem{MarcatiNatalini}
P. Marcati and R. Natalini,
\emph{Convergence of the pseudo-viscosity approximation for conservation laws},
Nonlinear Anal. Theory Methods Appl. \textbf{23} (1994), no. 5, 621--628,
\doi{10.1016/0362-546x(94)90241-0}.

\bibitem{MatsumuraNishihara1994}
A. Matsumura and K. Nishihara,
\emph{Asymptotics toward the rarefaction wave of the solutions of Burgers'
equation with nonlinear degenerate viscosity},
Nonlinear Anal. Theory Methods Appl. \textbf{23} (1994), 605--614,
\doi{10.1016/0362-546x(94)90239-9}.

\bibitem{NessyahuTassa}
H. Nessyahu and T. Tassa,
\emph{Convergence rate of approximate solutions to conservation laws with
initial rarefactions},
SIAM J. Numer. Anal. \textbf{31} (1994), no. 3, 628--654,
\doi{10.1137/0731034}.

\bibitem{OttoL1}
F. Otto,
\emph{$L^1$-contraction and uniqueness for quasilinear elliptic--parabolic equations},
J. Differential Equations \textbf{131} (1996), no. 1, 20--38,
\doi{10.1006/jdeq.1996.0155}.

\bibitem{RichtmyerMorton}
R. D. Richtmyer and K. W. Morton,
\emph{Difference Methods for Initial-Value Problems}, 2nd ed.,
Interscience, New York, 1967.

\bibitem{Simon}
J. Simon, \emph{Compact sets in the space $L^p(0,T;B)$},
Ann. Mat. Pura Appl. (4) \textbf{146} (1986), 65--96,
\doi{10.1007/BF01762360}.

\bibitem{TadmorTassa}
E. Tadmor and T. Tassa,
\emph{On the homogenization of oscillatory solutions to nonlinear
convection--diffusion equations},
Adv. Math. Sci. Appl. \textbf{7} (1997), no. 1, 93--117.

\bibitem{VazquezPME}
J. L. V\'azquez, \emph{The Porous Medium Equation: Mathematical Theory},
Oxford University Press, Oxford, 2006,
\doi{10.1093/acprof:oso/9780198569039.001.0001}.

\bibitem{vNR}
J. von Neumann and R. D. Richtmyer,
\emph{A method for the numerical calculation of hydrodynamic shocks},
J. Appl. Phys. \textbf{21} (1950), 232--237,
\doi{10.1063/1.1699639}.

\bibitem{WangWangYin}
J. Wang, L. Wang, and J. Yin,
\emph{Well-posedness of BV entropy solutions for conservation laws
with nonlinear and possibly degenerate physical viscosity},
J. Differential Equations \textbf{489} (2027), Part 2, 114877,
\doi{10.1016/j.jde.2026.114877}.

\bibitem{YangYuan}
T. Yang and G. Yuan,
\emph{Nonuniqueness of weak solutions for flux-limited diffusion equation},
Ann. Appl. Math. \textbf{42} (2026), no. 3, 273--280,
\doi{10.4208/aam.OA-2026-0023}.

\bibitem{YoshidaMulti}
N. Yoshida,
\emph{Decay properties of solutions toward a multiwave pattern to the
Cauchy problem for the scalar conservation law with degenerate flux
and viscosity},
J. Differential Equations \textbf{263} (2017), no. 11, 7513--7558,
\doi{10.1016/j.jde.2017.08.008}.

\end{thebibliography}
\end{document}